\documentclass[12pt]{article}

\usepackage[margin=1in]{geometry}
\usepackage{amsmath,amssymb,amsthm,mathtools,mathrsfs,bm}
\usepackage{hyperref}
\usepackage{graphicx}
\usepackage{color}
\usepackage{xcolor}
\usepackage[section]{placeins}

\numberwithin{equation}{section}
\newtheorem{theorem}{Theorem}[section]
\newtheorem{lemma}[theorem]{Lemma}
\newtheorem{proposition}[theorem]{Proposition}

\newtheorem{definition}[theorem]{Definition}

\newcommand{\E}{\mathbb E}
\newcommand{\Pp}{\mathbb P}
\newcommand{\Var}{\operatorname{Var}}
\newcommand{\Cov}{\operatorname{Cov}}
\newcommand{\tr}{\operatorname{tr}}
\newcommand{\op}{\mathrm{op}}
\newcommand{\F}{\mathrm F}
\newcommand{\TV}{\mathrm{TV}}
\newcommand{\dd}{\,\mathrm d}
\newcommand{\cI}{\mathcal I}
\newcommand{\Id}{\mathrm I}
\newcommand{\R}{\mathbb{R}}

\newcommand{\norm}[1]{\left\lVert #1\right\rVert}
\newcommand{\Hel}{\mathrm H}
\newcommand{\abs}[1]{\left\lvert #1\right\rvert}
\newcommand{\Off}{\operatorname{OffBlk}}
\DeclareMathOperator{\KL}{KL}

\begin{document}
\title{Local Asymptotic Normality for Partially Observed Fractional Stochastic Volatility Models with Non-Gaussian Noise}
\author{
Zhang Cong\thanks{School of Management, Zhejiang University, Hangzhou, China.
Email: 12520040@zju.edu.cn}
\and
Xiao Weilin\thanks{School of Management, Zhejiang University, Hangzhou, China.
Email: wlxiao@zju.edu.cn}
}
\date{}
\maketitle
\begin{abstract}
We establish local asymptotic normality for a partially observed
fractional stochastic volatility model in which the latent log-volatility
follows a Gaussian autoregressive process driven by fractional Gaussian
noise and the observations are contaminated by additive log-chi-square
noise. The result covers both the antipersistent and long-memory regimes.
We establish convergence of the normalized Fisher information matrix
to a positive-definite limit and show that the location score and the
covariance parameter scores are asymptotically independent in the
long-memory regime. The proof relies on independent-block approximations,
conditional Poincar\'e inequalities, and Hellinger distance estimates.
For the long-memory case, an innovation transformation is employed
to overcome the nonsummability of the latent Gaussian covariance.
\end{abstract}
\section{The model and the main result}
Let $(\varepsilon_t^H)_{t\in\mathbb Z}$ be fractional Gaussian noise and let
\begin{equation}\label{eq:model}
 X_t=\alpha X_{t-1}+\sigma\varepsilon_t^H,\qquad
 U_t=\mu+X_t+\psi_t,\qquad
 \psi_t=\log Z_t^2-\E\log Z_0^2,
\end{equation}
where $(\mu,\alpha,\sigma,H)\in\R\times(-1,1)\times(0,\infty)\times(0,1)$, the $Z_t$ are independent $N(0,1)$ variables independent of the Gaussian signal. The signal is taken in its stationary solution. Only $U_{1:n}$ is observed. In the proof use
\[
 \theta=(\mu,\vartheta),\qquad \vartheta=(\alpha,\eta,H),\qquad\eta=\log\sigma^2,
\]
with an interior true value $\theta_0=(\mu_0,\vartheta_0)$ satisfying
$0<H_0<1$. For every sample length $m$, write
$\Gamma_m(\vartheta)=\Cov_\vartheta(X_{1:m})$ and let
$\varphi_{\Gamma_m(\vartheta)}$ denote the centered Gaussian density
with this covariance. Write $P_{n,\theta}$ for the law of $U_{1:n}$, with density
$p_{n,\theta}$. For any observed index set $I$, write
$P_{I,\theta}$ for the law of $U_I$, with density $p_{I,\theta}$.
The full observed score, Fisher information, and null expectation are
\[
 S_n=\left.\nabla_\theta\log p_{n,\theta}(U_{1:n})\right|_{\theta_0},
 \qquad \cI_n=\E_{\theta_0}(S_nS_n^\top),
 \qquad \E_0=\E_{\theta_0}.
\]
At a general parameter $\theta$, the full observed Fisher information is
\[
 \cI_n(\theta)=4\int_{\R^n}
 (\nabla_\theta\sqrt{p_{n,\theta}(u)})
 (\nabla_\theta\sqrt{p_{n,\theta}(u)})^\top\,\dd u,
 \qquad \cI_n=\cI_n(\theta_0).
\]

\begin{theorem}
\label{thm:FSV-LAN}
Let $H_0\in(0,1/2)\cup(1/2,1)$. Define
\[
R_n=\operatorname{diag}
\bigl(r_{n,\mu},\sqrt n,\sqrt n,\sqrt n\bigr),
\]
where
\[
r_{n,\mu}=
\begin{cases}
\sqrt n, & 0<H_0<1/2,\\
n^{1-H_0}, & 1/2<H_0<1.
\end{cases}
\]
Put $\Delta_n=R_n^{-1}S_n$, where $S_n$ is the full observed score defined above.

Then there exists a positive-definite matrix
$\mathcal I(\theta_0)\in\mathbb R^{4\times4}$
such that
\[
R_n^{-1}\mathbb E_{\theta_0}
[S_nS_n^\top]R_n^{-1}
\longrightarrow\mathcal I(\theta_0),
\]
and
\begin{equation}
\Delta_n
\xrightarrow{\mathcal L}
N_4(0,\mathcal I(\theta_0)).\label{eq:target-clt}    
\end{equation}
Moreover, for every fixed $h\in\mathbb R^4$,
\begin{align}\label{eq:target-lan}
&\log
\frac{p_{n,\theta_0+R_n^{-1}h}(U_{1:n})}
     {p_{n,\theta_0}(U_{1:n})}\\
&\quad=
h^\top\Delta_n
-\frac12h^\top\mathcal I(\theta_0)h
+o_{\mathbb P_{\theta_0}}(1).
\end{align}

Writing $\vartheta=(\alpha,\eta,H)$ for the covariance subvector, the
limiting information matrix has the form
\[
\mathcal I(\theta_0)=
\begin{cases}
\begin{pmatrix}
\mathcal I_{\mu\mu}&\mathcal I_{\mu\vartheta}\\
\mathcal I_{\vartheta\mu}&
\mathcal I_{\vartheta\vartheta}
\end{pmatrix},
&0<H_0<1/2,\\[8pt]
\begin{pmatrix}
\mathcal I_{\mu\mu}&0\\
0&\mathcal I_{\vartheta\vartheta}
\end{pmatrix},
&1/2<H_0<1.
\end{cases}
\]
In particular, for $H_0>1/2$, the limiting
location score is independent of the limiting
score for $(\alpha,\eta,H)$.
\end{theorem}

\section{Preliminary}
\subsection{Chi-square distribution}
Denote $c_\psi=\E\log Z_0^2$ and $\tau^2=\Var(\psi_0)=\pi^2/2$. The density of $\psi=\log Z^2-c_\psi$ is
\begin{equation}\label{eq:q}
 q(z)=\frac1{\sqrt{2\pi}}\exp\left(\frac{z+c_\psi}{2}-\frac{e^{z+c_\psi}}2\right).
\end{equation}
For an actual residual $\psi_i$ put
\[
 W_i=\frac{e^{\psi_i+c_\psi}}2=\frac{Z_i^2}{2},\qquad
 \rho_i=W_i-\frac12=\frac{H_2(Z_i)}2.
\]
$H_i$ is the Hermite polynomial. For a vector of residuals of length $m$, write $W=(W_1,\ldots,W_m)^\top$ and $\rho=(\rho_1,\ldots,\rho_m)^\top$. Then
\begin{equation}\label{eq:q-derivatives}
 (\log q)'(\psi_i)=-\rho_i,\qquad
 (\log q)^{(r)}(\psi_i)=-W_i\quad(r\ge2),
\end{equation}
and
\begin{equation}\label{eq:q-hermite}
 \frac{q'(\psi_i)}{q(\psi_i)}=-\frac{H_2(Z_i)}2,\qquad
 \frac{q''(\psi_i)}{q(\psi_i)}=\frac{H_4(Z_i)+2H_2(Z_i)}4.
\end{equation}
For every fixed $p\ge1$,
\begin{equation}\label{eq:maxW}
 \left\|\max_{i\le n}W_i\right\|_{L^p}\le C_p\log(2+n),\qquad
 \| W\|_{L^p(\ell^2)}\le C_p\sqrt n.
\end{equation}
The one-dimensional $q$ is log-concave and has finite Poincar\'e constant $C_\psi$. 

\subsection{Hellinger distance and contiguity}
Throughout the paper, for a matrix $A$, we write
\[
\|A\|_{\mathrm{op}}
=\sup_{\|x\|=1}\|Ax\|,
\qquad
\|A\|_{\mathrm F}
=\bigl(\operatorname{tr}(A^\top A)\bigr)^{1/2}.
\]
For a measurable function $f$, its $L^p$-norm with respect
to a measure $\nu$ is defined by
\[
\|f\|_{L^p(\nu)}
=\left(\int |f|^p\,d\nu\right)^{1/p},
\qquad 1\le p<\infty.
\]
We write $\|f\|_p=\|f\|_{L^p(\nu)}$ when the underlying
measure is clear. For probability measures $P$ and $Q$
on the same measurable space, their total variation
distance is
\[
\|P-Q\|_{\mathrm{TV}}
=\sup_{A\in\mathcal F}|P(A)-Q(A)|
=\frac12\int |p-q|\,d\nu,
\]
where $p=dP/d\nu$ and $q=dQ/d\nu$ are densities with
respect to a common dominating measure $\nu$.

\begin{definition}[Hellinger distance, see e.g. \cite{Basu2011,LeCamYang2000}]
For two probability measures $P$ and $Q$ dominated by
a common measure $\nu$, the Hellinger distance is defined by
\[
\Hel(P,Q)
=
\left(
\int
\left(
\sqrt{p}
-
\sqrt{q}
\right)^2
d\nu
\right)^{1/2}.
\]   
\end{definition}
Denote the Kullback–Leibler divergence($KL$) by $KL(P||Q) = \int\left(\log\left(p/q\right)\right)\,dP$. There is a close correlation between $KL$, $TV$ and the Hellinger distance. One can easily check 
\begin{align*}
&\Hel^2(P,Q) \le KL(P||Q),\\
&\frac{1}{2}\Hel^2(P,Q) \le \|P-Q\|_{\TV} \le \Hel(P,Q).
\end{align*}

Finally, we introduce a key lemma for our work. 
\begin{lemma}\label{lem:heat}
Let $\Gamma_0,\Gamma_1$ be positive definite and suppose the symmetric matrix $B=\Gamma_1-\Gamma_0$ has zero diagonal. If $P_\Gamma$ denotes the distribution of $N(0,\Gamma)+\psi$ with iid log--$\chi_1^2$ coordinates, then
\begin{equation}\label{eq:heat}
 \Hel(P_{\Gamma_1},P_{\Gamma_0})
 \le\frac{\|B\|_{\F}}{4\sqrt2}.
\end{equation}
\end{lemma}

\begin{proof}
Let
\[
\Gamma_t=\Gamma_0+tB,\qquad
p_t=p_{\Gamma_t},\qquad 0\le t\le1.
\]
Since $\Gamma_t$ is positive definite, the Gaussian
heat equation gives
\[
\partial_t p_t(u)
=\frac12\sum_{i,j=1}^n
B_{ij}\partial_{u_i u_j}^2p_t(u).
\]
Writing
\[
p_t(u)=\int_{\mathbb R^n}
\varphi_{\Gamma_t}(x)
\prod_{k=1}^nq(u_k-x_k)\,dx,
\]
and using $B_{ii}=0$, we obtain
\[
\begin{aligned}
\partial_t p_t(u)
&=\frac12\sum_{i\ne j}B_{ij}
\int_{\mathbb R^n}\varphi_{\Gamma_t}(x)
q'(u_i-x_i)q'(u_j-x_j)
\prod_{k\ne i,j}q(u_k-x_k)\,dx\\
&=\frac12p_t(u)
\mathbb E_t\left[
\sum_{i\ne j}B_{ij}\rho_i\rho_j
\,\middle|\,U=u
\right],
\end{aligned}
\]
where
\[
\rho_i=-\frac{q'(\psi_i)}{q(\psi_i)}
=\frac{e^{\psi_i+c_\psi}-1}{2}
=\frac{Z_i^2-1}{2}.
\]
In particular,
\[
\mathbb E\rho_i=0,\qquad
\mathbb E\rho_i^2=\frac12.
\]
By independence and $B_{ii}=0$,
\[
\begin{aligned}
\mathbb E\left(
\sum_{i\ne j}B_{ij}\rho_i\rho_j
\right)^2
&=\sum_{i\ne j}\sum_{k\ne l}
B_{ij}B_{kl}
\mathbb E(\rho_i\rho_j\rho_k\rho_l)\\
&=\frac14\sum_{i\ne j}
\left(B_{ij}^2+B_{ij}B_{ji}\right)\\
&=\frac12\|B\|_{\mathrm F}^2.
\end{aligned}
\]
Consequently, conditional Jensen's inequality yields
\[
\begin{aligned}
\left\|\partial_t\sqrt{p_t}\right\|_2^2
&=\frac14\int_{\mathbb R^n}
\frac{(\partial_t p_t(u))^2}{p_t(u)}\,du\\
&=\frac1{16}\mathbb E_t\left[
\left(
\mathbb E_t\left[
\sum_{i\ne j}B_{ij}\rho_i\rho_j
\,\middle|\,U
\right]\right)^2
\right]\\
&\le\frac1{16}\mathbb E
\left(\sum_{i\ne j}B_{ij}\rho_i\rho_j\right)^2\\
&=\frac1{32}\|B\|_{\mathrm F}^2.
\end{aligned}
\]
Hence, by Minkowski's inequality,
\[
\begin{aligned}
\Hel(P_{\Gamma_1},P_{\Gamma_0})
&=\left\|\int_0^1\partial_t\sqrt{p_t}\,dt\right\|_2\\
&\le\int_0^1
\left\|\partial_t\sqrt{p_t}\right\|_2\,dt\\
&\le\frac{\|B\|_{\mathrm F}}{4\sqrt2}.
\end{aligned}
\]

This proves \eqref{eq:heat}.
\end{proof}

\subsection{Contiguity}

We recall the notion of contiguity and Le Cam's first
lemma; see \cite{LeCamYang2000}.

\begin{definition}[Contiguity]
Let $(P_n)$ and $(Q_n)$ be sequences of probability
measures on the same sequence of measurable spaces.
We say that $(Q_n)$ is contiguous with respect to $(P_n)$,
written as $Q_n\triangleleft P_n$, if, for every sequence
of measurable sets $(A_n)$,
\[
P_n(A_n)\longrightarrow 0
\quad\Longrightarrow\quad
Q_n(A_n)\longrightarrow 0.
\]
The two sequences are mutually contiguous if
$Q_n\triangleleft P_n$ and $P_n\triangleleft Q_n$.
\end{definition}

\begin{lemma}[Le Cam's first lemma]
Suppose that $Q_n\ll P_n$ and let
\[
\Lambda_n=\frac{dQ_n}{dP_n}.
\]
If, under $P_n$,
\[
\Lambda_n\xrightarrow{\mathcal L}L,
\qquad L\ge 0,
\]
then
\[
Q_n\triangleleft P_n
\quad\Longleftrightarrow\quad
\mathbb E L=1.
\]
In particular, if $\mathbb E L=1$ and
$\mathbb P(L>0)=1$, then $(P_n)$ and $(Q_n)$
are mutually contiguous.
\end{lemma}

In particular, suppose that
\[
\log\frac{dQ_n}{dP_n}
=h^\top\Delta_n-\frac12h^\top\mathcal I h
+o_{P_n}(1),
\qquad
\Delta_n\xrightarrow{\mathcal L}N(0,\mathcal I),
\]
where $\mathcal I$ is positive definite. Then
\[
\frac{dQ_n}{dP_n}
\xrightarrow{\mathcal L}
\exp\left(h^\top Z-\frac12h^\top\mathcal I h\right),
\qquad Z\sim N(0,\mathcal I).
\]
Since
\[
\mathbb E\exp\left(
h^\top Z-\frac12h^\top\mathcal I h
\right)=1,
\]
and the limiting likelihood ratio is strictly positive
almost surely, Le Cam's first lemma yields
\[
Q_n\triangleleft P_n,
\qquad
P_n\triangleleft Q_n.
\]
Consequently, for any sequence of statistics $(F_n)$,
\[
F_n=o_{P_n}(1)
\quad\Longleftrightarrow\quad
F_n=o_{Q_n}(1).
\]

Define the Gaussian local likelihood ratio, for $h\in\R^3$, by
\[
 \Lambda_n^X(h):=
 \frac{\varphi_{\Gamma_n(\vartheta_0+h/\sqrt n)}(X_{1:n})}
 {\varphi_{\Gamma_n(\vartheta_0)}(X_{1:n})}.
\]
\subsection{Blocking and deletion of gaps}\label{sec:block}
To approximate the dependent observed experiment by independent blocks,
retain blocks of length $b$ separated by gaps of length $g$.
Let $r=b+g$ and draw a phase $R$ uniformly in $\{0,\ldots,r-1\}$,
independently of the data. Define the deleted and retained index sets by
\[
 J(R)=\{1\le t\le n:(t-1+R)\bmod r\in\{b,\ldots,r-1\}\},
 \qquad I(R)=\{1,\ldots,n\}\setminus J(R).
\]
For a given phase, write $I=I(R)$ and $J=J(R)$, so that
$J=I^c$, where the complement is taken in $\{1,\ldots,n\}$.
Each coordinate is deleted with probability $\delta=g/(b+g)$,
and $|J|\le Cn\delta$ when $n/(b+g)\to\infty$.
Throughout, $I$ denotes the retained index set and $B_j$ denotes an
individual retained block (or group). Write $M_n=M_n(R)$ for the number
of nonempty retained blocks (or groups) for the given phase and block and gap
lengths. For the periodic deletion rule, uniformly in $R$,
\[
 M_n=\frac{n}{b+g}+O(1).
\]
If $g/b\to0$ and $b/n\to0$, then $M_n\sim n/b$. The same asymptotic
formula holds when a bounded number of initial retained blocks are merged
into one group.
For any partition of $I$ into retained blocks or groups $B_j$ and any
matrix $A=(A_{st})_{s,t\in I}$, define the off-block operator by
\[
 (\Off(A))_{st}=
 \begin{cases}
  0,&s,t\in B_j\text{ for some }j,\\
  A_{st},&s\text{ and }t\text{ belong to distinct groups}.
 \end{cases}
\]

\section{Proof of the antipersistent case}
In this section, let $0 < H_0 < 1/2$. For retained $I$, the observed marginal scores satisfy $S_I=\left.\nabla_\theta\log p_{I,\theta}(U_I)\right|_{\theta_0}=\E_0[S_n\mid U_I]$ and $S_{I,a}=\E_0[S_{n,a}\mid U_I]$, $a \in \{\mu,\alpha,\eta,H\}$.
\subsection{Uniform Toeplitz estimates}
The spectral density of $X$ is
\begin{equation}\label{eq:f}
 f_\vartheta(\lambda)=\frac{e^\eta f_H(\lambda)}{1+\alpha^2-2\alpha\cos\lambda}.
\end{equation}
For an integrable spectral function $s$, use the normalized Toeplitz
matrix $T_m(s)$ throughout, defined by
\[
 (T_m(s))_{jk}=\frac{1}{2\pi}\int_{-\pi}^{\pi}
 e^{i(j-k)\lambda}s(\lambda)\,\dd\lambda,
 \qquad 1\le j,k\le m.
\]
Fix a compact neighborhood $K$ of $\theta_0$ contained in the
antipersistent parameter region. Choose fixed constants $H_-$, $H_+$
and $\alpha_*$ such that
\[
 0<H_-<\inf_{\theta\in K}H\le\sup_{\theta\in K}H<H_+<1/2,
 \qquad \sup_{\theta\in K}|\alpha|<\alpha_*<1.
\]
The strict inequalities allow the same bounds on a slightly larger
compact neighborhood. The known fGn spectral formula gives, uniformly
on $K$,
\begin{equation}\label{eq:zero}
 f_\vartheta(\lambda)\asymp|\lambda|^{1-2H},\qquad
 |\partial_\lambda f_\vartheta(\lambda)|\le C|\lambda|^{-2H-\epsilon}.
\end{equation}
For every multi-index $\beta\in\mathbb N_0^3$ with $1\le|\beta|\le3$, and every fixed $\epsilon>0$,
\begin{equation}\label{eq:freq-bounds}
 |\partial_\vartheta^\beta f_\vartheta(\lambda)|
 \le C_{K,\epsilon}|\lambda|^{1-2H-\epsilon},\qquad
 |\partial_\lambda\partial_\vartheta^\beta f_\vartheta(\lambda)|
 \le C_{K,\epsilon}|\lambda|^{-2H-\epsilon}.
\end{equation}
Indeed derivatives of the strictly positive AR factor are bounded on $K\times[-\pi,\pi]$, while each derivative in $H$ produces a finite sum of powers of $\log|\lambda|$ multiplying the fGn power. The explicit fGn formula and its differentiated aliasing sum justify the frequency differentiations in \eqref{eq:freq-bounds}. The exponent in the notation of \cite[Assumption 2.1]{Cohen2013} is $\kappa(\theta)=2H-1\in(-1,0)$.

Let $\Gamma_m(\vartheta)$ be as defined in Section~1. For $1\le|\beta|\le3$, set
\[
 A_{m,\beta}(\vartheta)=\Gamma_m(\vartheta)^{-1/2}
 \partial_\vartheta^\beta\Gamma_m(\vartheta)
 \Gamma_m(\vartheta)^{-1/2}.
\]
For $a\in\{\alpha,\eta,H\}$ write $A_{m,a}(\vartheta)$ for the corresponding first-derivative matrix.

\begin{lemma}\label{lem:Toeplitz}
For every $1\le|\beta|\le3$ and $\epsilon>0$,
\begin{equation}\label{eq:Toeplitz}
 \sup_{\theta\in K}\|A_{m,\beta}(\vartheta)\|_{\F}\le C_K\sqrt m,
 \qquad
 \sup_{\theta\in K}\|A_{m,\beta}(\vartheta)\|_{\op}
 \le C_{K,\epsilon}m^\epsilon.
\end{equation}
For $\beta,\gamma$ of orders at most three,
\begin{equation}\label{eq:trace}
 \sup_{\theta\in K}\frac1m\left|\tr(A_{m,\beta}A_{m,\gamma})
 -\frac m{2\pi}\int_{-\pi}^\pi
 \frac{\partial^\beta f_\vartheta(\lambda)\partial^\gamma f_\vartheta(\lambda)}{f_\vartheta(\lambda)^2}\dd\lambda\right|\longrightarrow0,
\end{equation}
where the derivatives are in $(\alpha,\eta,H)$.
\end{lemma}
\begin{proof}
The covariance representation is $\Gamma_m=T_m(f_\vartheta)$ under the normalized convention above. The uniform trace assertion is exactly the case $p=2$, $f_1=f_2=f_\vartheta$, $g_1=\partial^\beta f_\vartheta$ and $g_2=\partial^\gamma f_\vartheta$ of \cite[Theorem 3.3]{Cohen2013}. To apply that theorem, use the two spectral exponents $\kappa=2H-1$ and the same exponent for each $g_\ell$; the condition $p(\beta_{\rm thm}-\alpha_{\rm thm})<1$ is $0<1$. Both the compact-uniform differentiability and the required upper and lower spectral power envelopes follow from \eqref{eq:zero}--\eqref{eq:freq-bounds}. Taking $\gamma=\beta$ gives the Frobenius bound.

For the operator norm, use the elementary quadratic-form domination
$-T_m(|g|)\preceq T_m(g)\preceq T_m(|g|)$, followed by \cite[Lemma 3.1]{Cohen2013} for $f=f_\vartheta$ and $|g|=|\partial^\beta f_\vartheta|$. For any arbitrarily small $\delta>0$, lower and upper envelopes have exponents $\kappa-\delta$ and $\kappa+\delta$, respectively. The lemma gives an operator bound $Cm^{2\delta}$. Choosing $2\delta\le\epsilon$ proves \eqref{eq:Toeplitz}, uniformly on $K$.
\end{proof}

\begin{lemma}\label{lem:local-Gauss}
For $\vartheta_n(t)=\vartheta_0+th/\sqrt n$ with bounded $h\in\mathbb R^3$, define
\[
 \mathcal R_n(t)=\Gamma_n(\vartheta_0)^{-1/2}\Gamma_n(\vartheta_n(t))\Gamma_n(\vartheta_0)^{-1/2}.
\]
Uniformly for $0\le t\le1$,
\begin{equation}\label{eq:R}
 \|\mathcal R_n(t)-\Id_n\|_{\F}=O_h(1),\qquad
 \|\mathcal R_n(t)-\Id_n\|_{\op}=O_{h,\epsilon}(n^{-1/2+\epsilon})=o(1).
\end{equation}
For each fixed $p>1$, the $p$-th moments of this ratio and the reverse
ratio are uniformly bounded.
\end{lemma}
\begin{proof}
For any fixed nonzero vector $x$,
\[
 \left|\frac\dd{\dd t}\log\{x^\top\Gamma_n(\vartheta_n(t))x\}\right|
 \le\frac{\|h\|}{\sqrt n}\sum_{a\in\{\alpha,\eta,H\}}\|A_{n,a}(\vartheta_n(t))\|_{\op}
 \le C_{h,\epsilon}n^{-1/2+\epsilon}.
\]
Integration yields the L\"owner inequalities $e^{-d_n}\Gamma_n(\vartheta_0)\preceq\Gamma_n(\vartheta_n(t))\preceq e^{d_n}\Gamma_n(\vartheta_0)$ with $d_n=O(n^{-1/2+\epsilon})$. This proves the operator part of \eqref{eq:R}. Moreover,
\[
 \|(\mathcal R_n)^{\prime}(t)\|_{\F}\le\frac{C_h}{\sqrt n}
 \sum_{a\in\{\alpha,\eta,H\}}\|A_{n,a}(\vartheta_n(t))\|_{\F}\le C_h,
\]
because the preceding L\"owner comparison bounds the two exterior factors uniformly. Integration gives the Frobenius part.

Let $e_{j,n}$ denote the eigenvalues of $\mathcal R_n(1)-\Id_n$.
The Gaussian likelihood-ratio moment formula gives
\[
 \log\E_{\vartheta_0}[(\Lambda_n^X(h))^p]
 =-\frac{p-1}{2}\sum_j\log(1+e_{j,n})
 -\frac12\sum_j\log(1-(p-1)e_{j,n}).
\]
Since $\max_j|e_{j,n}|=o(1)$, the linear terms cancel and the expression is at most $C_p\sum_j e_{j,n}^2=O(1)$. Reversing the roles of the two local covariance matrices yields the reverse bound.
\end{proof}

\subsection{Deletion of gaps and independent-block approximation}
For a single block of size $m$, abbreviate $X=X_{1:m}$, $U=U_{1:m}$, and $\Gamma_m=\Gamma_m(\vartheta)$. The joint density of $(X_{1:m},U_{1:m})$ is
\[
 \varphi_{\Gamma_m(\vartheta)}(x)\prod_{i=1}^m q(u_i-\mu-x_i).
\]
Let $G=\Gamma_m^{-1/2}X\sim N_m(0,\Id_m)$. The four complete-data parameter scores are
\begin{equation}\label{eq:complete-scores}
 Q_{\mu}=\sum_{i=1}^m\rho_i,
 \qquad Q_a=\frac12\{G^\top A_{m,a}G-\tr A_{m,a}\},\quad
 a\in\{\alpha,\eta,H\}.
\end{equation}
The complete-data scores are centered, and $Q_\mu$ is independent of $(Q_\alpha,Q_\eta,Q_H)$ under the true joint distribution. This does \emph{not} imply orthogonality of their observed projections. Fisher's identity gives
\begin{equation}\label{eq:obs-score}
 S_{m,a}(U)=\E(Q_a\mid U),\qquad a\in\{\mu,\alpha,\eta,H\}.
\end{equation}

\begin{lemma}\label{lem:grad}
Uniformly in $\theta\in K$ (where $K$ also restricts $\mu$ to a compact interval), for any fixed $p\ge2$ and $a\in\{\mu,\alpha,\eta,H\}$,
\begin{equation}\label{eq:score-Lp}
 \|S_{m,a}(U)\|_{L^p}\le C_p\sqrt m,
 \qquad
 \|\nabla_u S_{m,a}(U)\|_{L^p(\ell^2)}
 \le C_p\sqrt{m\log(2+m)}.
\end{equation}
\end{lemma}
\begin{proof}
Since $Q_\mu$ is a sum of independent centered second-chaos variables and each $Q_a$, $a\ne\mu$, is a centered Gaussian quadratic form, hypercontractivity and Lemma~\ref{lem:Toeplitz} imply $\|Q_a\|_p\le C_p\sqrt m$. Conditional Jensen proves the first inequality.

For covariance parameters $a\ne\mu$ the score does not depend on the observation coordinates within the complete density. Differentiating the conditional integral in \eqref{eq:obs-score},
\begin{equation}\label{eq:cov-grad}
 \nabla_uS_{m,a}=-\Cov(Q_a,\rho\mid U).
\end{equation}
The observed density is log-concave because it is a convolution of log-concave densities. Direct differentiation of its log density yields
\[
 -\nabla_u^2\log p_{m,\theta}(U)
 =\operatorname{diag}\{\E(W_i\mid U)\}-\Cov(\rho\mid U),
\]
hence $\Cov(\rho\mid U)\preceq\operatorname{diag}\E(W_i\mid U)$. The conditional density of $G$ given $U=u$ is proportional to
\[
 e^{-\|g\|^2/2}\prod_{i=1}^m q(u_i-\mu-(\Gamma_m^{1/2}g)_i).
\]
Its negative log-density Hessian is
\[
 \Id_m+\Gamma_m^{1/2}\operatorname{diag}(W_i)\Gamma_m^{1/2}\succeq\Id_m.
\]
Since $\nabla_g Q_a=A_{m,a}G$ (evaluated at $g=G$),
conditional Brascamp--Lieb gives
\[
 \Var(Q_a\mid U)\le\E(\|A_{m,a}G\|^2\mid U).
\]
Consequently
\[
 \|\nabla_uS_{m,a}\|^2
 \le\E(\|A_{m,a}G\|^2\mid U)\max_i\E(W_i\mid U).
\]
All fixed moments of $\|A_{m,a}G\|$ are $O(\sqrt m)$ by $\|A_{m,a}\|_{\F}=O(\sqrt m)$ and Gaussian hypercontractivity. Also, $\|\max_iW_i\|_p=O(\log(2+m))$. Cauchy--Schwarz, conditional Jensen and H\"older prove the second inequality for $a\ne\mu$.

For the location parameter one must account for the explicit $u$-dependence of $Q_\mu$:
\begin{equation}\label{eq:mu-grad}
 \nabla_uS_{m,\mu}=\E( W\mid U)-\Cov(Q_\mu,\rho\mid U).
\end{equation}
Here $\nabla_g Q_\mu=-\Gamma_m^{1/2}W$ (evaluated at $g=G$). Conditional Brascamp--Lieb therefore gives
\[
 \Var(Q_\mu\mid U)
 \le\E( W^\top\Gamma_m W\mid U)
 \le C_K\E(\| W\|^2\mid U),
\]
where $\sup_m\|\Gamma_m\|_{\op}<\infty$ in the antipersistent range. Using the same conditional covariance bound and \eqref{eq:maxW} proves the location-gradient estimate; the explicit term $\E( W\mid U)$ has $L^p(\ell^2)$ norm $O(\sqrt m)$.
\end{proof}

\begin{lemma}\label{lem:Poincare}
Let $n\ge1$, $\theta\in K$, and $I\subseteq\{1,\ldots,n\}$ be deterministic.
For every continuously differentiable function $F:\R^n\to\R$ such that
\[
 \E_\theta\left[F(U_{1:n})^2+
 \sum_{j\notin I}|\partial_{u_j}F(U_{1:n})|^2\right]<\infty,
\]
the conditional distribution of $U_{I^c}$ given $U_I$ obeys,
$P_{I,\theta}$-almost surely,
\begin{equation}\label{eq:condP}
 \Var_\theta(F(U_{1:n})\mid U_I)
 \le C_*\E_\theta\left[
 \sum_{j\notin I}|\partial_{u_j}F(U_{1:n})|^2
 \,\middle|\,U_I\right],
\end{equation}
where $\partial_{u_j}F$ is the derivative in the $j$th observation
coordinate and $C_*$ is uniform in $n$, $I$, $\theta\in K$, and $F$.
\end{lemma}

\begin{proof}
The case $I^c=\varnothing$ is immediate. First suppose that $F$ is
continuously differentiable with compact support.

The conditional density of $X_{1:n}$ given $U_I=u_I$ is proportional to
\[
 \exp\left(-\frac12x^\top\Gamma_n(\vartheta)^{-1}x\right)
 \prod_{i\in I}q(u_i-\mu-x_i).
\]
Since $q$ is log-concave,
\[
 \nabla_x^2\left\{
   \frac12x^\top\Gamma_n(\vartheta)^{-1}x
   -\sum_{i\in I}\log q(u_i-\mu-x_i)
 \right\}\succeq\Gamma_n(\vartheta)^{-1}.
\]
By independence of $\psi_{I^c}$ and $(X_{1:n},U_I)$, the same
conditional density holds given $U_I$ and $\psi_{I^c}$.
Regarding $F(U_{1:n})$ as a function of $X_{1:n}$ and $\psi_{I^c}$
with $U_I$ fixed, the chain rule gives
\[
 \partial_{x_j}F(U_{1:n})=
 \begin{cases}
  \partial_{u_j}F(U_{1:n}),&j\notin I,\\
  0,&j\in I,
 \end{cases}
\]
\[
 \partial_{\psi_j}F(U_{1:n})=\partial_{u_j}F(U_{1:n}),\quad
 j\notin I.
\]
By the Brascamp--Lieb inequality and the preceding Hessian bound,
\[
\begin{aligned}
 &\Var_\theta(F(U_{1:n})\mid U_I,\psi_{I^c})\\
 &\quad\leq\E_\theta\left[
   \nabla_x F(U_{1:n})^\top\Gamma_n(\vartheta)
   \nabla_x F(U_{1:n})
   \,\middle|\, U_I,\psi_{I^c}\right]\\
 &\quad\leq\|\Gamma_n(\vartheta)\|_{\op}
 \E_\theta\left[
   \sum_{j\notin I}|\partial_{u_j}F(U_{1:n})|^2
   \,\middle|\, U_I,\psi_{I^c}\right].
\end{aligned}
\]
The conditional density of $X_{1:n}$ given $U_I$ does not depend on
$\psi_{I^c}$. Differentiation under the integral is justified by the
bounded first derivatives of $F$. Thus, for $j\notin I$,
\[
\begin{aligned}
 &\partial_{\psi_j}\E_\theta[F(U_{1:n})\mid U_I,\psi_{I^c}]\\
 &\quad=\E_\theta[\partial_{\psi_j}F(U_{1:n})\mid U_I,\psi_{I^c}]\\
 &\quad=\E_\theta[\partial_{u_j}F(U_{1:n})\mid U_I,\psi_{I^c}].
\end{aligned}
\]
Here $\partial_{\psi_j}$ acts on the conditioning value of $\psi_j$.
Tensorizing the one-dimensional Poincar\'e inequality
(\cite[Corollary~4.3]{Bobkov}) for the conditional law of $\psi_{I^c}$
given $U_I$ and applying Jensen's inequality, we obtain
\[
\begin{aligned}
 &\Var_\theta(\E_\theta[F(U_{1:n})\mid U_I,\psi_{I^c}]\mid U_I)\\
 &\quad\leq C_\psi\E_\theta\left[
   \sum_{j\notin I}\left|
   \E_\theta[\partial_{u_j}F(U_{1:n})\mid U_I,\psi_{I^c}]
   \right|^2\,\middle|\, U_I\right]\\
 &\quad\leq C_\psi\E_\theta\left[
   \sum_{j\notin I}|\partial_{u_j}F(U_{1:n})|^2\,\middle|\, U_I
 \right].
\end{aligned}
\]
Consequently,
\[
\begin{aligned}
 &\Var_\theta(F(U_{1:n})\mid U_I)\\
 &\quad=\E_\theta[\Var_\theta(F(U_{1:n})\mid U_I,\psi_{I^c})\mid U_I]\\
 &\qquad+\Var_\theta(\E_\theta[F(U_{1:n})\mid U_I,\psi_{I^c}]\mid U_I)\\
 &\quad\leq (\|\Gamma_n(\vartheta)\|_{\op}+C_\psi)
 \E_\theta\left[
   \sum_{j\notin I}|\partial_{u_j}F(U_{1:n})|^2\,\middle|\, U_I
 \right].
\end{aligned}
\]
By the Toeplitz representation and \eqref{eq:zero},
\[
 \sup_{\substack{n\geq1\\\theta\in K}}
 \|\Gamma_n(\vartheta)\|_{\op}
 \leq\sup_{\substack{\theta\in K\\\lambda\in[-\pi,\pi]}}
 f_\vartheta(\lambda)<\infty,
\]
so that
\[
 C_*=\sup_{\substack{n\geq1\\\theta\in K}}
 \|\Gamma_n(\vartheta)\|_{\op}+C_\psi<\infty.
\]

For a general $F$ satisfying the stated integrability condition, choose
$\chi\in C_c^\infty(\R^n)$ with $0\leq\chi\leq1$ and $\chi=1$ near
the origin. For $m\geq1$, put
\[
 F_m(u)=\chi(u/m)F(u),\qquad u\in\R^n.
\]
Then $F_m\in C_c^1(\R^n)$ and
\[
 \partial_{u_j}F_m(u)
 =\chi(u/m)\partial_{u_j}F(u)
  +\frac1m(\partial_{u_j}\chi)(u/m)F(u).
\]
By dominated convergence and the integrability assumption, as $m\to\infty$,
\[
\begin{aligned}
 &\E_\theta\left[
   |F_m(U_{1:n})-F(U_{1:n})|^2
   \,\middle|\, U_I\right]\\
 &\quad+\E_\theta\left[
   \sum_{j\notin I}|\partial_{u_j}F_m(U_{1:n})
                    -\partial_{u_j}F(U_{1:n})|^2
   \,\middle|\, U_I\right]
 \longrightarrow0\qquad\text{a.s.}
\end{aligned}
\]
Applying the preceding inequality to $F_m$ and passing to the limit
proves \eqref{eq:condP}.
\end{proof}

Define the Fisher information of the observed marginal $P_{I,\theta}$ by
\[
 \cI_I(\theta)=4\int_{\R^{|I|}}
 (\nabla_\theta\sqrt{p_{I,\theta}(u_I)})
 (\nabla_\theta\sqrt{p_{I,\theta}(u_I)})^\top\,\dd u_I.
\]
At the true parameter, write
\[
 S_I=\left.\nabla_\theta\log p_{I,\theta}(U_I)\right|_{\theta=\theta_0},
 \qquad \cI_I=\cI_I(\theta_0)=\E_0(S_IS_I^\top).
\]
Marginalizing the score gives $S_I=\E_0(S_n\mid U_I)$, and hence
\begin{equation}\label{eq:info-delete}
 \cI_n-\cI_I=\E\{( S_n- S_I)( S_n- S_I)^\top\}\succeq0.
\end{equation}
Fix $b_n\asymp n^c$ and $g_n\asymp n^a$ with $0<a<c<1$.
Use the periodic deletion rule of Section~\ref{sec:block} with these
$b_n,g_n$, and put $\delta_n=g_n/(b_n+g_n)$.
Apply \eqref{eq:condP} to the four scores and average over the random
phase $R$, using Lemma~\ref{lem:grad}:
\begin{equation}\label{eq:lost}
 \frac1n\E_R\E_{\theta_0}\| S_n- S_{I(R)}\|^2
 \le C\delta_n\log(2+n)=O(n^{a-c}\log n)=o(1).
\end{equation}
In particular,
\begin{equation}\label{eq:lost-info}
 \frac1n\E_R\|\cI_n-\cI_{I(R)}\|_{\op}=o(1).
\end{equation}

For a given phase $R$, let $B_1,\ldots,B_{M_n}$ be its nonempty
retained blocks and write $I=I(R)=\bigcup_{j=1}^{M_n}B_j$. The independent-block experiment is defined once by
\[
 Q_{I,\theta}=\bigotimes_{j=1}^{M_n}P_{B_j,\theta},
 \qquad q_{I,\theta}(u_I)=\prod_{j=1}^{M_n}p_{B_j,\theta}(u_{B_j}).
\]
Define the Fisher information of $Q_{I,\theta}$ by
\[
 \begin{aligned}
 \cI_I^Q(\theta)
 &=\int_{\R^{|I|}}
 (\nabla_\theta\log q_{I,\theta}(u_I))
 (\nabla_\theta\log q_{I,\theta}(u_I))^\top
 q_{I,\theta}(u_I)\,\dd u_I\\
 &=4\int_{\R^{|I|}}
 (\nabla_\theta\sqrt{q_{I,\theta}(u_I)})
 (\nabla_\theta\sqrt{q_{I,\theta}(u_I)})^\top\,\dd u_I\\
 &=\sum_{j=1}^{M_n}\cI_{|B_j|}(\theta).
 \end{aligned}
\]
The last equality follows from stationarity, independence of the blocks,
and the zero means of the block scores.

The Gaussian signal covariances of $P_{I,\theta}$ and
$Q_{I,\theta}$ are respectively
\[
 \Gamma_n(\vartheta)_{I,I},\qquad
 \operatorname{diag}\bigl(
 \Gamma_n(\vartheta)_{B_j,B_j}:1\le j\le M_n\bigr).
\] Their difference is
\[
\begin{aligned}
 &\Gamma_n(\vartheta)_{I,I}
 -\operatorname{diag}\bigl(\Gamma_n(\vartheta)_{B_1,B_1},\ldots,
   \Gamma_n(\vartheta)_{B_{M_n},B_{M_n}}\bigr)\\
 &\qquad=\Off\bigl(\Gamma_n(\vartheta)_{I,I}\bigr).
\end{aligned}
\]
Write $\gamma_{\alpha,\eta,H}(k)=\Cov_\vartheta(X_0,X_k)$ for
$k\in\mathbb Z$. For $k\ge2$, the fGn covariance satisfies
\[
\begin{aligned}
 \Cov(\varepsilon_0^H,\varepsilon_k^H)
 &=\frac12\bigl((k+1)^{2H}-2k^{2H}+(k-1)^{2H}\bigr)\\
 &=H(2H-1)\int_{-1}^1(1-|u|)(k+u)^{2H-2}\,\dd u.
\end{aligned}
\]
By the definition of $H_+$, symmetry and the bounded covariances at
lags $0$ and $1$,
\[
 |\Cov(\varepsilon_0^H,\varepsilon_k^H)|
 \le C_K(1+|k|)^{2H_+-2},\qquad k\in\mathbb Z.
\]
From the stationary representation
$X_t=e^{\eta/2}\sum_{\ell\ge0}\alpha^\ell\varepsilon^H_{t-\ell}$,
\[
\begin{aligned}
 \gamma_{\alpha,\eta,H}(k)
 &=e^\eta\sum_{\ell_1,\ell_2\ge0}\alpha^{\ell_1+\ell_2}
   \Cov(\varepsilon_0^H,\varepsilon^H_{k+\ell_1-\ell_2})\\
 &=\frac{e^\eta}{1-\alpha^2}\sum_{\ell\in\mathbb Z}\alpha^{|\ell|}
   \Cov(\varepsilon_0^H,\varepsilon^H_{k+\ell}).
\end{aligned}
\]
Splitting the last sum at $|\ell|=k/2$ and using $|\alpha|\le\alpha_*$,
we obtain, for $k\ge2$,
\[
\begin{aligned}
 |\gamma_{\alpha,\eta,H}(k)|
 &\le C_K\left\{(1+k)^{2H_+-2}
     \sum_{|\ell|\le k/2}\alpha_*^{|\ell|}
     +\sum_{|\ell|>k/2}\alpha_*^{|\ell|}\right\}\\
 &\le C_K\bigl((1+k)^{2H_+-2}+\alpha_*^{k/2}\bigr)\\
 &\le C_K(1+k)^{2H_+-2}.
\end{aligned}
\]
Enlarging $C_K$ if necessary gives the same bound for $k=0,1$.

For the Frobenius norm, symmetry and the definition of $\Off$ give
\[
\begin{aligned}
 &\|\Off(\Gamma_n(\vartheta)_{I,I})\|_{\F}^2\\
 &=2\sum_{j=1}^{M_n-1}\sum_{s\in B_j}
   \sum_{\substack{t\in I\\t>\max B_j}}
   |\gamma_{\alpha,\eta,H}(t-s)|^2\\
 &=2\sum_{k=g_n+1}^{n-1}|\gamma_{\alpha,\eta,H}(k)|^2
   \sum_{j=1}^{M_n-1}\sum_{s\in B_j}
   \mathbf1_{\{s+k\in I,\ s+k>\max B_j\}}.
\end{aligned}
\]
For fixed $j$ and $k$, a nonzero indicator requires
\[
 \max B_j+g_n+1-k\le s\le\max B_j,
\]
since consecutive retained blocks are separated by $g_n$ deleted
indices. Hence the number of such $s$ is at most $k-g_n$, and in
particular
\[
 \sum_{j=1}^{M_n-1}\sum_{s\in B_j}
 \mathbf1_{\{s+k\in I,\ s+k>\max B_j\}}
 \le (M_n-1)k\le C\frac{n}{b_n}k.
\]
Using the covariance bound and $4H_+-3<-1$, we obtain
\begin{equation}\label{eq:crossblocks}
\begin{aligned}
 \|\Off(\Gamma_n(\vartheta)_{I,I})\|_{\F}^2
 &\le C\frac{n}{b_n}\sum_{k\ge g_n}k(1+k)^{4H_+-4}\\
 &\le C\frac{n}{b_n}\int_{g_n}^\infty x^{4H_+-3}\,\dd x\\
 &=\frac{C}{2-4H_+}\frac{n}{b_n}g_n^{4H_+-2}\\
 &\le C_K\frac{n}{b_n}g_n^{4H_+-2}.
\end{aligned}
\end{equation}
Both Gaussian covariance matrices are positive definite, and their
difference $\Off(\Gamma_n(\vartheta)_{I,I})$ has zero diagonal.
Both experiments have the same iid additive noise law and the same
location shift. Put $\varepsilon_n=n^{(1-c)/2+a(2H_+-1)}$.
By Lemma~\ref{lem:heat} and \eqref{eq:crossblocks}, uniformly in the
phase $R$ and $\theta\in K$,
\begin{equation}\label{eq:epsilon}
\begin{aligned}
 \Hel(P_{I,\theta},Q_{I,\theta})
 &\le\frac{1}{4\sqrt2}\|\Off(\Gamma_n(\vartheta)_{I,I})\|_{\F}\\
 &\le C\left(\frac{n}{b_n}\right)^{1/2}g_n^{2H_+-1}\\
 &\le C n^{(1-c)/2+a(2H_+-1)}=C\varepsilon_n,
\end{aligned}
\end{equation}
Since $2H_+-1<0$, choose
\begin{equation}\label{eq:powers}
 0<a<c<1,\qquad a(1-2H_+)>\frac{1-c}{2}.
\end{equation}
Such exponents exist for every $H_+<1/2$.
It follows that $\varepsilon_n=o(1)$.

\subsection{Comparison of the four-dimensional Fisher information matrices}
\begin{lemma}\label{lem:sqrt}
For $|\beta|\le2$ in the \emph{four} parameters, the marginal densities of the retained experiment and of the independent-block experiment satisfy
\begin{equation}\label{eq:sqrt}
 \sup_{\theta\in K}\bigl(\|\partial_\theta^\beta\sqrt{p_{I,\theta}}\|_2
 +\|\partial_\theta^\beta\sqrt{q_{I,\theta}}\|_2\bigr)
 \le C_K n^{|\beta|/2}.
\end{equation}
\end{lemma}
\begin{proof}
Use the joint density $\varphi_{\Gamma_n(\vartheta)}(x)\prod q(u_i-\mu-x_i)$ and denote its log-density parameter derivatives, for $a_1,a_2\in\{\mu,\alpha,\eta,H\}$, by $Q_{a_1},Q_{a_1,a_2}$. Their norms satisfy
\[
 \|Q_{a_1}\|_4\le C\sqrt n,\qquad \|Q_{a_1,a_2}\|_2\le Cn.
\]
For $a_1,a_2$ among the covariance parameters, these bounds follow from Lemma~\ref{lem:Toeplitz}, Gaussian quadratic-form moments and the exact formula for differentiated inverse covariance matrices. For $a_1=\mu$, $Q_\mu=\sum\rho_i$; for $a_1=a_2=\mu$, $Q_{\mu,\mu}=-\sum W_i$; for mixed $(\mu,a_2)$, $Q_{\mu,a_2}=0$ for $a_2\ne\mu$. These have the same (or smaller) moment orders.

For the retained experiment, differentiation under the complete-data integral gives
\[
 \partial_{a_1}\sqrt{p_{I,\theta}}
 =\frac12\sqrt{p_{I,\theta}}\,\E_\theta(Q_{a_1}\mid U_I),
\]
\[
\begin{aligned}
 \partial_{a_1}\partial_{a_2}\sqrt{p_{I,\theta}}
 =\sqrt{p_{I,\theta}}\bigg\{&
 \frac12\E_\theta(Q_{a_1,a_2}+Q_{a_1}Q_{a_2}\mid U_I)\\
 &-\frac14\E_\theta(Q_{a_1}\mid U_I)\E_\theta(Q_{a_2}\mid U_I)\bigg\}.
\end{aligned}
\]
For $q_{I,\theta}$ the same identities hold with expectations under the
joint auxiliary law of the retained observations and their latent variables,
and with $Q_{a_1}$ and $Q_{a_1,a_2}$ replaced by the corresponding sums
of complete-data block log-density derivatives. The sums of the first
and second derivatives have $L^4$ and $L^2$ norms bounded by
$C\sqrt n$ and $Cn$, respectively: the first derivatives are independent,
centered second-chaos variables, and the second derivatives satisfy the
triangle inequality with total block length at most $n$.
Conditional Jensen and H\"older give \eqref{eq:sqrt}, uniformly in the phase.
\end{proof}

Fix a unit direction $v\in\mathbb R^4$, with $K'$ a slightly larger compact neighborhood, \eqref{eq:epsilon} holds uniformly on $K'$. A centered difference quotient and Lemma~\ref{lem:sqrt} gives, for sufficiently small $t>0$,
\[
 \|\partial_v(\sqrt{p_{I,\theta}}-\sqrt{q_{I,\theta}})\|_2
 \le\frac{C\varepsilon_n}{t}+Cnt
\]
where $\varepsilon_n$ occurs in \eqref{eq:epsilon}. Choosing $t=\sqrt{\varepsilon_n/n}$ yields
\begin{equation}\label{eq:score-deriv-close}
 \|\partial_v(\sqrt{p_{I,\theta}}-\sqrt{q_{I,\theta}})\|_2
 \le C\sqrt{n\varepsilon_n}.
\end{equation}
Since
\[
 \begin{aligned}
 v^\top\cI_I(\theta)v&=4\|\partial_v\sqrt{p_{I,\theta}}\|_2^2,\\
 v^\top\cI_I^Q(\theta)v&=4\|\partial_v\sqrt{q_{I,\theta}}\|_2^2,
 \end{aligned}
\]
and both information matrices have norm $O(n)$,
\begin{equation}\label{eq:info-close}
 \frac1n\|\cI_I(\theta)-\cI_I^Q(\theta)\|_{\op}
 \le C\sqrt{\varepsilon_n},
\end{equation}
again uniformly in the deletion shift and in $K$.

Let $F_m(\theta)=\cI_m(\theta)/m$. The independent-block information is the sum of the block informations. Since at most two incomplete boundary blocks have length at most $b_n$, and each observed block has information at most $C$ times its size,
\[
 \left\|\frac{\cI_I^Q(\theta)}n-F_{b_n}(\theta)\right\|_{\op}
 \le C\left(\frac{g_n}{b_n}+\frac{b_n}{n}\right).
\]
By averaging \eqref{eq:lost-info} and combining it with \eqref{eq:info-close},
\begin{equation}\label{eq:multiscale}
 \|F_n(\theta)-F_{b_n}(\theta)\|_{\op}
 \le C\Bigl[n^{a-c}\log(2+n)+n^{c-1}
 +n^{(1-c)/4+a(H_+-1/2)}\Bigr].
\end{equation}
Uniformity in $\theta\in K$ follows by applying the deletion estimate at each $\theta$ and using the same deterministic majorants.

\begin{proposition}\label{prop:info}
There exists a continuous, symmetric, nonnegative-definite $4\times4$ matrix-valued function $\cI(\theta)$ on a neighborhood of $\theta_0$ such that, uniformly on a slightly smaller compact neighborhood,
\begin{equation}\label{eq:info-limit}
 \frac{\cI_n(\theta)}n\longrightarrow\cI(\theta).
\end{equation}
\end{proposition}
\begin{proof}
Choose a fixed $a$ and an interval $0<a<c_-<c_+<1$ such that
\[
 a(1-2H_+)>\frac{1-c_-}{2}.
\]
For every integer $b$ with $n^{c_-}\le b\le n^{c_+}$, repeat the preceding construction with gaps $g=\lfloor n^a\rfloor$. The constants in \eqref{eq:crossblocks}, \eqref{eq:sqrt} and \eqref{eq:lost} are independent of $b$ and of the phase. Thus, for some $\delta>0$,
\begin{equation}\label{eq:uniform-multiscale}
 \sup_{\theta\in K}\sup_{n^{c_-}\le b\le n^{c_+}}
 \|F_n(\theta)-F_b(\theta)\|_{\op}\le Cn^{-\delta}.
\end{equation}
Fix $1<r<c_+/c_-$. If $m\le k\le m^r$, choose
$N=\lceil k^{1/c_+}\rceil$. For sufficiently large $m$,
\[
 k^{1/c_+}\le N
 \le m^{r/c_+}+1\le m^{1/c_-},
\]
so that $m,k\in[N^{c_-},N^{c_+}]$. By
\eqref{eq:uniform-multiscale},
\[
\begin{aligned}
 \sup_{\theta\in K}\|F_k(\theta)-F_m(\theta)\|_{\op}
 &\le 2CN^{-\delta}\\
 &\le 2Cm^{-\delta_1},
\end{aligned}
\]
where $\delta_1=\delta/c_+>0$.

For arbitrary $k>m$, fix $1<r_0<r$ and put
$m_j=\lfloor m^{r_0^j}\rfloor$, $j\ge0$.
Since
\[
 \frac{\log m_{j+1}}{\log m_j}
 \le
 \frac{r_0^{j+1}\log m}{r_0^j\log m-\log 2}
 \le r
\]
for all sufficiently large $m$, the preceding comparison
applies to each consecutive pair. Choose $\ell\ge0$ such that
$m_\ell\le k<m_{\ell+1}$. Using $m_j^{} \ge
m^{r_0^j}/2$, we obtain
\[
\begin{aligned}
 &\sup_{\theta\in K}
 \|F_k(\theta)-F_m(\theta)\|_{\op}\\
 &\quad\le C\sum_{j=0}^{\ell}m_j^{-\delta_1}\\
 &\quad\le C'\sum_{j\ge0}m^{-\delta_1r_0^j}\\
 &\quad\le
 \frac{C'm^{-\delta_1}}
 {1-m^{-\delta_1(r_0-1)}}\\
 &\quad\le C''m^{-\delta_1}\longrightarrow0,
\end{aligned}
\]
where the penultimate inequality follows from
$r_0^j\ge1+j(r_0-1)$. Hence $(F_n)$ is uniformly Cauchy
on $K$. Since each $F_n$ is continuous, the uniform limit
is continuous.
Hence $(F_n)$ is uniformly Cauchy. Each $F_n$ is continuous in parameters, so the uniform limit is continuous.
\end{proof}

\begin{lemma}\label{lem:positive}
For $\theta_0$ as above, there exists $c>0$ such that
\begin{equation}\label{eq:positive}
 \cI_n(\theta_0)\succeq cn\Id_4\quad\text{for all sufficiently large }n.
\end{equation}
\end{lemma}
\begin{proof}
Set $T_{n,0}=n^{-1}\sum_{t=1}^n U_t$. For each fixed nonnegative integer lag $k$, define the centered observable second-moment statistic
\[
 T_{n,k+1}=\frac1{n-k}\sum_{t=1}^{n-k}(U_t-\mu_0)(U_{t+k}-\mu_0)
 -\mathbf1_{\{k=0\}}\Var(\psi_0).
\]
At the true value, $\E T_{n,0}=\mu_0$ and $\E T_{n,k+1}=\gamma_{\alpha,\eta,H}(k)$. The derivative with respect to $\mu$ of every second-moment expectation vanishes at $\mu_0$. Therefore the Jacobian of the selected moments is block diagonal, with its first entry equal to $1$.

The three frequency functions $\partial_\eta\log f=1$, $\partial_\alpha\log f=2(\cos\lambda-\alpha)/(1+\alpha^2-2\alpha\cos\lambda)$ and $\partial_H\log f=-2\log|\lambda|+O(1)$ are linearly independent: the logarithmic singularity first eliminates the $H$ coefficient; the rational function is nonconstant for $|\alpha|<1$; then the scale coefficient must vanish. Hence the infinite array of the Fourier coefficients $\partial_a\gamma_{\alpha,\eta,H}(k)$, $k\ge0$, has column rank three. Some finite selection $k_1,k_2,k_3$ therefore gives a nonsingular $3\times3$ covariance-moment Jacobian. Let $T_n=(T_{n,0},T_{n,k_1+1},T_{n,k_2+1},T_{n,k_3+1})^\top$.
The resulting $4\times4$ Jacobian of $\E_\theta T_n$ at $\theta_0$ is nonsingular.

For $0<H<1/2$, $\sum_k|\gamma_{\alpha,\eta,H}(k)|<\infty$; the independent $\psi_t$ have finite moments of all orders. Wick's formula and independence show that the covariance of the four selected statistics has operator norm at most $C/n$ (also for their cross covariances). By the score identity,
the matrix $\Cov_{\theta_0}(T_n,S_n)$ equals this fixed nonsingular Jacobian.
For each $v\in\mathbb R^4$,
\[
 \sigma_{\min}^2\big(\Cov_{\theta_0}(T_n,S_n)\big)\|v\|^2
 \le \|\Cov_{\theta_0}(T_n,v^\top S_n)\|^2
 \le \frac Cn\,v^\top\cI_nv.
\]
The smallest singular value is positive and independent of $n$ for
$n>\max(k_1,k_2,k_3)$, proving \eqref{eq:positive}.
\end{proof}
\subsection{Four-dimensional score CLT and Local block LAN}

For a block of length $b$, define the complete-data score vector
\[
 Q_b=(Q_\mu,Q_\alpha,Q_\eta,Q_H)^\top,
\]
where the components are given by \eqref{eq:complete-scores} with $m=b$.
By Fisher's identity, $S_b=\E_\theta[Q_b\mid U_{1:b}]$.
The components of $Q_b$ are second-chaos variables (on the independent Gaussian coordinates driving $X$ and $(Z_t)$). Hence for any fixed $v\in\mathbb R^4$,
\begin{equation}\label{eq:block-fourth}
 \E_{\theta_0}|v^\top S_b|^4
 \le \E_{\theta_0}|v^\top Q_b|^4
 \le C\|v\|^4b^2.
\end{equation}
Let $\widetilde S_n$ be the sum of the \emph{exact observed} block scores under the independent-block product experiment $Q_{I,\theta_0}$. By Proposition~\ref{prop:info}, $\Var(\widetilde S_n)/n\to\cI(\theta_0)\succ0$. Since $M_n\asymp n/b_n\to\infty$, \eqref{eq:block-fourth} gives the Lyapunov ratio $O(M_n^{-1})\to0$. The Cram\'er--Wold theorem implies
\begin{equation}\label{eq:prod-clt}
 \widetilde S_n/\sqrt n\xrightarrow{\mathcal L} N_4(0,\cI(\theta_0)).
\end{equation}
The same statistic has the same limit under the true retained-data law by \eqref{eq:epsilon}.

From \eqref{eq:score-deriv-close},
\[
 \frac1n\int\left\|\sqrt{p_{I,\theta_0}}\,S_I
 -\sqrt{q_{I,\theta_0}}\,\widetilde S_n\right\|^2\dd u=o(1).
\]
The ratios $\sqrt{q_{I,\theta_0}/p_{I,\theta_0}}$ converge to $1$ in the true retained-data probability, and $\widetilde S_n/\sqrt n$ is tight under that law. Thus
\[
 (S_I-\widetilde S_n)/\sqrt n=o_{\Pp}(1).
\]
Finally \eqref{eq:lost} gives $(S_n-S_I)/\sqrt n=o_{\Pp}(1)$ under the enlarged experiment with independent random phase. The complete score $S_n$ does not depend on the phase, so \eqref{eq:target-clt} follows in the antipersistent case.

For a block of length $b$ and parameter indices
$a_1,a_2,a_3\in\{\mu,\alpha,\eta,H\}$, write
\[
 Q_{a_1,\ldots,a_r}
 =\partial_{a_1}\cdots\partial_{a_r}
 \log\left\{\varphi_{\Gamma_b(\vartheta)}(x)
 \prod_{i=1}^b q(u_i-\mu-x_i)\right\},
 \qquad r=1,2,3.
\]
The following moment bounds hold:
\begin{equation}\label{eq:complete-derivs}
 \|Q_{a_1}\|_{L^p}\le C_p\sqrt b,\quad
 \|Q_{a_1,a_2}\|_{L^p}\le C_pb,\quad
 \|Q_{a_1,a_2,a_3}\|_{L^p}\le C_pb^{3/2}\qquad(p\ge2\text{ fixed}).
\end{equation}
For covariance indices these follow by differentiating the Gaussian log density and Lemma~\ref{lem:Toeplitz} with $\epsilon<1/4$. Every mixed derivative $Q_{\mu,a_1}$ with $a_1\ne\mu$ vanishes, while
\[
 Q_{\mu,\mu}=-\sum_{i=1}^bW_i,\qquad
 Q_{\mu,\mu,\mu}=\sum_{i=1}^bW_i,
\]
so \eqref{eq:complete-derivs} also holds for repeated location derivatives. The mean of $Q_{a_1,a_2}$ need not be zero; this is why its upper bound is of order $b$.

For the \emph{observed} log likelihood $\ell_b=\log p_{b,\theta}(U_{1:b})$,
write $\ell_{b,a_1,\ldots,a_r}=\partial_{a_1}\cdots\partial_{a_r}\ell_b$
for $r=1,2,3$. Differentiation of the latent integral gives the exact identities
\begin{align}
 \ell_{b,a_1}&=\E(Q_{a_1}\mid U),\label{eq:obsd1}\\
 \ell_{b,a_1,a_2}&=\E(Q_{a_1,a_2}\mid U)+\Cov(Q_{a_1},Q_{a_2}\mid U),\label{eq:obsd2}\\
 \ell_{b,a_1,a_2,a_3}&=\E(Q_{a_1,a_2,a_3}\mid U)+\Cov(Q_{a_1,a_2},Q_{a_3}\mid U)\nonumber\\
 &\quad+\Cov(Q_{a_1,a_3},Q_{a_2}\mid U)+\Cov(Q_{a_2,a_3},Q_{a_1}\mid U)\nonumber\\
 &\quad+\kappa_3(Q_{a_1},Q_{a_2},Q_{a_3}\mid U).\label{eq:obsd3}
\end{align}
Conditional Jensen and H\"older applied to \eqref{eq:complete-derivs} yield
\begin{equation}\label{eq:obs-moments}
 \E|\ell_{b,a_1,a_2}|^2\le Cb^2,\qquad
 \E|\ell_{b,a_1,a_2,a_3}|^{p}\le C_pb^{3p/2}.
\end{equation}
These estimates hold for all mixed indices including $\mu$, and for any fixed $p\ge1$. We next justify their use uniformly along local paths rather than treating local consistency as an assumption.

\begin{lemma}\label{lem:full-Lp}
Fix $M>0$. For every $p>1$ the complete-data likelihood ratio of $(X_{1:n},U_{1:n})$ at $\theta_0+h/\sqrt n$ relative to $\theta_0$ has uniformly bounded $p$-th moment for $\|h\|\le M$. The same is true for reverse local likelihood ratios, uniformly along $\theta_0+th/\sqrt n$ ($0\le t\le1$). The observed likelihood ratios obey the same bound.
\end{lemma}
\begin{proof}
At the null, $X$ and $\psi$ are independent. Write $h=(h_\mu,h_\vartheta)$,
where $h_\vartheta\in\R^3$, and put $\delta=h_\mu/\sqrt n$.
The complete-data likelihood ratio is the product of the independent
factors $\Lambda_n^X(h_\vartheta)$ and $\Lambda_{n,\mu}(\delta)$.
The Gaussian factor is controlled by Lemma~\ref{lem:local-Gauss}.
By \eqref{eq:q}, the \emph{exact} location factor is
\begin{equation}\label{eq:mu-LR}
 \Lambda_{n,\mu}(\delta)
 :=\prod_{i=1}^n\frac{q(\psi_i-\delta)}{q(\psi_i)}
 =\exp\left\{-\frac{n\delta}{2}
 +(1-e^{-\delta})\sum_{i=1}^nW_i\right\},
\end{equation}
so, for $p>1$ and sufficiently large $n$,
\begin{equation}\label{eq:mu-Lp}
 \E_{\theta_0}\Lambda_{n,\mu}(\delta)^p
 =e^{-pn\delta/2}[1-p(1-e^{-\delta})]^{-n/2}
 \le C_{p,M}.
\end{equation}
The $\sqrt n$ and $n$ terms in the logarithm cancel, leaving $O(n\delta^2)=O_M(1)$. Reverse factors and intermediate local points are identical calculations with reversed offsets. Finally the observed ratio is the conditional expectation of the complete-data ratio given $U$, so the $L^p$ inequality follows by Jensen.
\end{proof}

To use \eqref{eq:obs-moments} under the null for a local parameter $\theta_t=\theta_0+th/\sqrt n$, first use those moment bounds under $P_{\theta_t}$ and then H\"older with the inverse local likelihood ratio in Lemma~\ref{lem:full-Lp}. Because $b\le n$, the resulting constants are uniform over $0\le t\le1$ and $\|h\|\le M$. In particular
\begin{equation}\label{eq:local-third}
 \sup_{0\le t\le1}\E_{\theta_0}
 |\ell_{b,a_1,a_2,a_3}(\theta_0+th/\sqrt n)|
 \le C_Mb^{3/2}.
\end{equation}

Let $\widetilde\ell_n$ be the independent-block log likelihood. Its Hessian is a sum of independent block Hessians. Bartlett's identity and Proposition~\ref{prop:info} give
\[
 -\frac1n\E\nabla^2\widetilde\ell_n(\theta_0)
 =\frac1n\cI_I^Q(\theta_0)\longrightarrow\cI(\theta_0).
\]
Since the block Hessian entries have second moment $O(b_n^2)$,
\[
 \Var\left(n^{-1}\partial_{a_1}\partial_{a_2}\widetilde\ell_n(\theta_0)\right)
 \le C\frac{M_nb_n^2}{n^2}=O(b_n/n)=o(1).
\]
The third-order integral Taylor remainder for $\theta_0+h/\sqrt n$ has expected absolute value at most
\[
 C_Mn^{-3/2}M_nb_n^{3/2}
 =O\bigl(\sqrt{b_n/n}\bigr)=o(1)
\]
by \eqref{eq:local-third}. Consequently, for every fixed $h$,
\begin{equation}\label{eq:prod-lan}
 \widetilde\ell_n(\theta_0+h/\sqrt n)-\widetilde\ell_n(\theta_0)
 =h^\top\frac{\widetilde S_n}{\sqrt n}
 -\frac12h^\top\cI(\theta_0)h+o_\Pp(1).
\end{equation}

\subsection{Full likelihood-ratio transfer}

Write $I=I(R)$ and $J=J(R)$, and fix $h\in\mathbb R^4$, with $0<H_0<1/2$.
Before we start the final proof of this section, it would be better to recall some notations defined until now. The three observed experiments involved are the full model
$P_{n,\theta}$, its genuine retained marginal $P_{I,\theta}$,
and the independent-block product $Q_{I,\theta}$ defined above.
Their scores are, respectively, $S_n$, $S_I$, and
$\widetilde S_n$. As above, $S_I$ is the conditional projection of
$S_n$ onto the retained observations, whereas $\widetilde S_n$
is the sum of the observed block scores;
these are not identical. The $Q_a$ appearing in complete-data
calculations denote scores, not probability measures.

For $\theta_n(h)=\theta_0+h/\sqrt n$, write the three local
likelihood ratios, all evaluated at the actual observed vectors, as
\[
\begin{aligned}
 \Lambda_n(h)
 &=\frac{p_{n,\theta_n(h)}(U_{1:n})}{p_{n,\theta_0}(U_{1:n})},\\
 \Lambda_I(h)
 &=\frac{p_{I,\theta_n(h)}(U_I)}{p_{I,\theta_0}(U_I)},\\
 \widetilde\Lambda_I(h)
 &=\frac{q_{I,\theta_n(h)}(U_I)}{q_{I,\theta_0}(U_I)}.
\end{aligned}
\]
In this subsection $o_{\Pp}(1)$ and $O_{\Pp}(1)$ involving the
random phase refer to the joint law of $U_{1:n}$ under
$P_{n,\theta_0}$ and its independent uniform phase $R$.
All three likelihood ratios are compared at the same $I=I(R)$.

\begin{proposition}\label{prop:short-memory-LAN}
For the model \eqref{eq:model} at any interior parameter $\theta_0$
with $0<H_0<1/2$, and for every fixed $h\in\mathbb R^4$,
\[
 \log\Lambda_n(h)
 =h^\top\frac{S_n}{\sqrt n}
 -\frac12h^\top\cI(\theta_0)h+o_{P_{n,\theta_0}}(1).
\]
Furthermore,
\[
 \frac{S_n}{\sqrt n}\xrightarrow{\mathcal L}
 N_4(0,\cI(\theta_0)),
 \qquad \cI(\theta_0)\succ0,
\]
where $\cI(\theta_0)$ is the limiting information matrix in
Proposition~\ref{prop:info}.
\end{proposition}
\begin{proof}
Let $P_R$ denote the distribution of the independent uniform
phase $R$ and put
\[
 \Pp:=P_{n,\theta_0}\otimes P_R.
\]
Marginalization gives
\begin{equation}\label{eq:LR-expect}
 \Lambda_I(h)=\E_{\Pp}[\Lambda_n(h)\mid U_I,R].
\end{equation}
Differentiating the integral representation of the log likelihood ratio
with respect to the observation vector yields
\begin{equation}\label{eq:LR-grad}
 \nabla_u\Lambda_n(h)
 =\frac{\Lambda_n(h)}{\sqrt n}
 \int_0^1\sum_{a\in\{\mu,\alpha,\eta,H\}}
 h_a\nabla_u S_{n,a}(\theta_0+th/\sqrt n;u)\,\dd t.
\end{equation}
By Lemmas~\ref{lem:grad} and \ref{lem:full-Lp},
using the reverse likelihood-ratio moment bound to change
the measure from $P_{n,\theta_0+th/\sqrt n}$ to $P_{n,\theta_0}$,
H\"older's inequality gives, uniformly over $\|h\|\le M$,
\begin{equation}\label{eq:LR-gradbound}
 \E_{\theta_0}\|\nabla_u\Lambda_n(h)\|^2
 \le C_M\log(2+n).
\end{equation}
Applying \eqref{eq:condP} and averaging over $R$ as in
\eqref{eq:lost}, we obtain
\begin{equation}\label{eq:LR-delete}
\begin{aligned}
 \E_{\Pp}|\Lambda_n(h)-\Lambda_I(h)|^2
 &\le C_*\E_R\E_{\theta_0}
 \sum_{i\in J}|\partial_{u_i}\Lambda_n(h)|^2\\
 &=C_*\delta_n\E_{\theta_0}\|\nabla_u\Lambda_n(h)\|^2\\
 &\le C_M\delta_n\log(2+n)=o(1).
\end{aligned}
\end{equation}

By \eqref{eq:epsilon}, for
$\theta\in\{\theta_0,\theta_n(h)\}$,
\[
\begin{aligned}
 \E_R\E_\theta
 \left|\frac{q_{I,\theta}(U_I)}{p_{I,\theta}(U_I)}-1\right|
 &=2\E_R\|P_{I,\theta}-Q_{I,\theta}\|_{\TV}\\
 &\le C\varepsilon_n=o(1).
\end{aligned}
\]
Moreover,
\[
 \frac{\mathrm d(P_{n,\theta_n(h)}\otimes P_R)}
      {\mathrm d\Pp}(U_{1:n},R)
 =\Lambda_n(h).
\]
The positive and reverse likelihood-ratio moment bounds in
Lemma~\ref{lem:full-Lp} imply mutual contiguity of
$\Pp$ and $P_{n,\theta_n(h)}\otimes P_R$.
Consequently,
\[
 \log\frac{p_{I,\theta_0}(U_I)}{q_{I,\theta_0}(U_I)}
 =o_{\Pp}(1),
 \qquad
 \log\frac{p_{I,\theta_n(h)}(U_I)}
          {q_{I,\theta_n(h)}(U_I)}
 =o_{\Pp}(1).
\]
It follows that
\begin{equation}\label{eq:ret-prod-LR}
\begin{aligned}
 \log\Lambda_I(h)-\log\widetilde\Lambda_I(h)
 &=\log\frac{p_{I,\theta_n(h)}(U_I)}
               {q_{I,\theta_n(h)}(U_I)}
 -\log\frac{p_{I,\theta_0}(U_I)}
               {q_{I,\theta_0}(U_I)}\\
 &=o_{\Pp}(1).
\end{aligned}
\end{equation}

For any event $A$ measurable with respect to $\sigma(R,U_I)$,
writing $A_s$ for its section at $R=s$, we have
\[
\begin{aligned}
 \left|\Pp(A)-\E_R[Q_{I,\theta_0}(A_R)]\right|
 &\le\E_R\|P_{I,\theta_0}-Q_{I,\theta_0}\|_{\TV}\\
 &\le C\varepsilon_n=o(1).
\end{aligned}
\]
Hence the uniform-in-$R$ results \eqref{eq:prod-lan}
and \eqref{eq:prod-clt} yield
\[
 \log\widetilde\Lambda_I(h)
 =h^\top\frac{\widetilde S_n}{\sqrt n}
 -\frac12h^\top\cI(\theta_0)h+o_{\Pp}(1),
\]
and
\[
 \frac{\widetilde S_n}{\sqrt n}
 \xrightarrow[\Pp]{\mathcal L}N_4(0,\cI(\theta_0)).
\]
Together with \eqref{eq:ret-prod-LR}, this implies
$\Lambda_I(h)^{-1}=O_{\Pp}(1)$. Thus, by
\eqref{eq:LR-delete},
\[
 \frac{\Lambda_n(h)}{\Lambda_I(h)}-1
 =\frac{\Lambda_n(h)-\Lambda_I(h)}{\Lambda_I(h)}
 =o_{\Pp}(1),
\]
and consequently,
\[
 \log\Lambda_n(h)-\log\Lambda_I(h)=o_{\Pp}(1).
\]

As established following \eqref{eq:prod-clt},
the score comparison \eqref{eq:score-deriv-close}
and the deletion estimate \eqref{eq:lost} give
\[
 \frac{S_n-\widetilde S_n}{\sqrt n}=o_{\Pp}(1).
\]
Therefore,
\[
\begin{aligned}
 \log\Lambda_n(h)
 &=\log\Lambda_I(h)+o_{\Pp}(1)\\
 &=\log\widetilde\Lambda_I(h)+o_{\Pp}(1)\\
 &=h^\top\frac{S_n}{\sqrt n}
 -\frac12h^\top\cI(\theta_0)h+o_{\Pp}(1).
\end{aligned}
\]
Moreover,
\[
 \frac{S_n}{\sqrt n}
 \xrightarrow[\Pp]{\mathcal L}N_4(0,\cI(\theta_0)).
\]
Since $\Lambda_n(h)$ and $S_n$ do not depend on $R$,
the preceding conclusions hold under $P_{n,\theta_0}$.
The positive definiteness of $\cI(\theta_0)$ follows
from Proposition~\ref{prop:info}.
\end{proof}

For $0<H<1/2$, summability of the signal covariance and $f_\vartheta(0)=0$ imply
\[
 \Var\left(n^{-1/2}\sum_{t=1}^nX_t\right)=o(1).
\]
Because $\psi_t$ are iid with $\Var(\psi_t)=\pi^2/2$, the classical iid CLT yields
\begin{equation}\label{eq:mu-mean}
 \sqrt n(\bar U_n-\mu)\xrightarrow{\mathcal L} N(0,\pi^2/2)
\end{equation}
where $\bar U = \frac{1}{n}\sum_{t=1}^{n}U_t$. Thus $\mu$ has a regular root-$n$ estimator in the antipersistent range. The observed information matrix can nevertheless have nonzero entries coupling $\mu$ with covariance parameters; the complete-data orthogonality does not survive conditional projection in general.

Finally the original vector is $\xi=(\mu,\alpha,\sigma,H)$, with transformation $\theta=(\mu,\alpha,\log\sigma^2,H)$. The information transforms as
\[
 \cI_\xi=\operatorname{diag}(1,1,2/\sigma_0,1)
 \cI(\theta_0)\operatorname{diag}(1,1,2/\sigma_0,1).
\]
All four entries are locally estimated at rate $\sqrt n$ for $H_0<1/2$. The long-memory regime $1/2<H_0<1$ is treated in the following section. The boundary case $H_0=1/2$ is not covered by the present proof.

\section{Proof of the long memory case}\label{sec:long-memory}
Throughout this section assume $1/2<H_0<1$.  We retain the
four-dimensional parameter $\theta=(\mu,\alpha,\eta,H)$ from
Section~1, write $\vartheta=(\alpha,\eta,H)$ for its covariance
subvector, and put $\vartheta_0=(\alpha_0,\eta_0,H_0)$,
$d=H_0-1/2$ and $\beta=2d\in(0,1)$.
For covariance-only local perturbations put
$\vartheta_n(h)=\vartheta_0+h/\sqrt n$ ($h\in\mathbb R^3$),
with $\mu=\mu_0$ fixed, and the full observed density remains $p_{n,\theta}$ as
in Section~1. We write
$S_{n,\vartheta}=(S_{n,\alpha},S_{n,\eta},S_{n,H})^\top$,
so that $S_n=(S_{n,\mu},S_{n,\vartheta}^\top)^\top$.

One key idea in the proof is inspired by
the innovation-based transformation of observations introduced
by Brouste and Kleptsyna \cite{BK2012}. Let $\Gamma_n(\vartheta)=\Cov_\vartheta(X_{1:n})$ and let
$L_n$ be the lower triangular innovation matrix, fixed at
$\vartheta_0$, such that
$L_n\Gamma_n(\vartheta_0)L_n^\top=\Id_n$.
We reserve $W_i$ for the gamma variables introduced before
\eqref{eq:q-derivatives}, and therefore denote the
\emph{whitened observations} by
\begin{equation}\label{lm:eq:Y}
Y=L_n(U_{1:n}-\mu_0\mathbf 1_n)
  =\zeta+L_n\psi, \qquad \zeta=L_nX_{1:n}\sim N_n(0,\Id_n)
\end{equation}
at the true parameter. The transformation is held fixed under
local perturbations of $\vartheta$. The density of the full whitened
observation under $(\mu_0,\vartheta_n(h))$ is
\[
 p^Y_{n,h}(y)=p_{n,(\mu_0,\vartheta_n(h))}
 (\mu_0\mathbf1_n+L_n^{-1}y)|\det L_n^{-1}|,
 \qquad y\in\R^n.
\]
For any $I\subseteq\{1,\ldots,n\}$,
write $P_{n,I,h}$ for the law of $Y_I$ under
$(\mu_0,\vartheta_n(h))$, with density $p^Y_{I,h}$.
For $a\in\{\alpha,\eta,H\}$,
\begin{equation}\label{lm:eq:whitened-score}
A^Y_{n,a}=L_n\partial_a\Gamma_n(\vartheta_0)L_n^\top,
\quad Q_{n,a}=\frac12\{\zeta^\top A^Y_{n,a}\zeta-\tr A^Y_{n,a}\},
\quad S_{n,a}=\E_0[Q_{n,a}\mid Y].
\end{equation}
The last equality is Fisher's identity for the \emph{observed}
non-Gaussian density. It also agrees with \eqref{eq:obs-score}.
The log--$\chi^2$ density $q$ remains the exact density
\eqref{eq:q} throughout; no Gaussian-mixture approximation is used.

\subsection{Spectral and Hellinger estimates}
\label{lm:sec:Gaussian}
Let $f_\vartheta(\lambda)=e^\eta f_H(\lambda)/|1-\alpha e^{-i\lambda}|^2$,
$s_a=\partial_a\log f_\vartheta|_{\vartheta_0}$,
$r_{n,h}=f_{\vartheta_0+h/\sqrt n}/f_{\vartheta_0}$, and
$K_n(h)=L_n\Gamma_n(\vartheta_0+h/\sqrt n)L_n^\top$.
Let $\Psi$ be the outer spectral factor of $f_{\vartheta_0}$,
normalized by $\Psi(0)>0$, so that
$|\Psi(e^{i\lambda})|^2=f_{\vartheta_0}(\lambda)$ almost everywhere.
Define the infinite Wold coefficients $c_k$ and the normalized inverse
Wold coefficients $a_k$ by
\[
 \Psi(z)=\sum_{k=0}^{\infty}c_kz^k,
 \qquad
 \Psi(z)^{-1}=\sum_{k=0}^{\infty}a_kz^k,
 \qquad |z|<1.
\]
Put $\ell_{t,k}=L_n(t,t-k)$ for $0\le k<t$ and $0$ otherwise,
and denote the $n\times n$ identity matrix by $\Id_n$.
For $a\in\{\alpha,\eta,H\}$, define
\[
 \widehat{s}_a(k)
 =\frac{1}{2\pi}\int_{-\pi}^{\pi}
 e^{ik\lambda}s_a(\lambda)\,d\lambda,
 \quad k\in\mathbb Z.
\]

\begin{lemma}\label{lm:lem:allG}
Fix an interior parameter $\vartheta_0$ with $1/2<H_0<1$ and
$M>0$. For every $a\in\{\alpha,\eta,H\}$ and all sufficiently
large $n$, the following hold with constants uniform in the
displayed ranges.

\smallskip
\noindent\textnormal{(i) Spectral factorization and finite-predictor coefficients.}
\begin{gather}
 |a_k|\le C(1+k)^{-1-d},\qquad k\ge0,\label{lm:eq:ar-coeff}\\
 \sum_{t=r}^n\sum_{k\ge0}|\ell_{t,k}-a_k|^2
 \le Cr^{-2d},\qquad 1\le r\le n.\label{lm:eq:row-error}
\end{gather}

\noindent\textnormal{(ii) Derivative bounds and local covariance expansion.}
\begin{gather}
 \|L_n\|_{\op}\le C,\label{lm:eq:whitening-op}\\
 \|A^Y_{n,a}\|_{\F}^2\le Cn,\label{lm:eq:G1}\\
 \sup_{\|h\|\le M}
 \left\|K_n(h)-\Id_n-
 \frac1{\sqrt n}\sum_a h_a A^Y_{n,a}\right\|_{\F}
 \le C_M n^{-1/2},\label{lm:eq:local-Taylor}\\
 \sup_{\|h\|\le M}\|K_n(h)-\Id_n\|_{\op}
 \le C_M\frac{1+\log n}{\sqrt n}.\label{lm:eq:G3}
\end{gather}

\noindent\textnormal{(iii) Finite--infinite innovation matrix comparison.}
\begin{gather}
 \|A^Y_{n,H}-T_n(s_H)\|_{\F}^2
 \le C(1+\log n)^3,\label{lm:eq:G2}\\
 \|A^Y_{n,\alpha}-T_n(s_\alpha)\|_{\F}^2
 \le C(1+\log n),\label{lm:eq:G2-alpha}\\
 A^Y_{n,\eta}=\Id_n,\qquad s_\eta\equiv1.\label{lm:eq:G2-eta}
\end{gather}

\noindent\textnormal{(iv) Fourier coefficients and the local Toeplitz expansion.}
\begin{equation}\label{lm:eq:s-Fourier}
 |\widehat s_a(k)|\le C(1+|k|)^{-1},\qquad k\ne0.
\end{equation}
Writing $\rho_{n,h}=r_{n,h}-1-n^{-1/2}\sum_a h_as_a$, we have
\begin{gather}
 \sup_{\|h\|\le M}\|T_n(\rho_{n,h})\|_{\F}
 \le C_M n^{-1/2},\label{lm:eq:Toeplitz-Taylor}\\
 \sup_{\|h\|\le M}\|K_n(h)-T_n(r_{n,h})\|_{\F}
 \le C_M\frac{(1+\log n)^{3/2}}{\sqrt n}.\label{lm:eq:G4}
\end{gather}
\end{lemma}
\begin{proof}
\textbf{Step 1 (Spectral factorization and finite-predictor coefficients).}
We establish part (i), using the finite-prediction representation of
Inoue--Kasahara \cite{IK}.
Since $2H_0=1+2d$, the exact fGn spectrum can be written as
\[
 f_{H_0}(\lambda)=C_{H_0}(1-\cos\lambda)
 \left\{|\lambda|^{-2-2d}
       +\sum_{j\ne0}|\lambda+2\pi j|^{-2-2d}\right\}.
\]
Using $1-\cos\lambda=|1-e^{-i\lambda}|^2/2$, the positive
factor in $f_{\vartheta_0}(\lambda)
=|1-e^{-i\lambda}|^{-2d}g(\lambda)$ is explicitly
\[
\begin{aligned}
 g(\lambda)=\frac{e^{\eta_0}C_{H_0}}
                    {2|1-\alpha_0e^{-i\lambda}|^2}
 \bigg\{&\left|\frac{1-e^{-i\lambda}}{\lambda}\right|^{2+2d}\\
 &+|1-e^{-i\lambda}|^{2+2d}
      \sum_{j\ne0}|\lambda+2\pi j|^{-2-2d}\bigg\}.
\end{aligned}
\]
%The first term extends smoothly and positively through $\lambda=0$,
%whereas the second is $O(|\lambda|^{2+2d})$; its second
%derivative is $O(|\lambda|^{2d})$. The aliasing sum and its
%derivatives are locally uniformly convergent away from zero.
$g$ is $2\pi$-periodic, strictly positive and belongs to
$C^{2,\gamma}(\mathbb T)$ for every $0<\gamma<2d$.
In particular $\log g\in C^{2,\gamma}(\mathbb T)$.

Write the outer spectral factor and its inverse, at the fixed
$\vartheta_0$, as \cite{IK},
\[
\Psi(z)=(1-z)^{-d}D(z),\qquad
 \Psi(z)^{-1}=(1-z)^dD(z)^{-1},\qquad |z|<1.
\]
Here $|D(e^{i\lambda})|^2=g(\lambda)$ and $D(0)>0$.
Since the Fourier coefficients of $\log g$ are
$O((1+|k|)^{-2-\gamma})$, their positive-frequency series
belongs to the weighted Wiener algebra with weight
$(1+k)^{1+\epsilon}$, for any $0<\epsilon<\gamma$. Choose the indices so that
$d<\epsilon<\gamma<2d$. Exponentiation in this algebra shows that the Taylor coefficients
of $D$ and $D^{-1}$ have summable $(1+k)^{1+\epsilon}$ weights.
Convolving them with
\[
 [z^k](1-z)^{-d}
 =\frac{\Gamma(k+d)}{\Gamma(d)\Gamma(k+1)},
 \qquad
 [z^k](1-z)^d=(-1)^k\binom{d}{k}
\]
and using the gamma-ratio asymptotics gives
\[
 c_k
   =\frac{D(1)}{\Gamma(d)}k^{d-1}+o(k^{d-1}),
 \qquad
 a_k
   =\frac{k^{-1-d}}{D(1)\Gamma(-d)}+o(k^{-1-d}).
\]
Thus \eqref{lm:eq:ar-coeff} holds, and
\begin{equation}\label{lm:eq:ar-tails}
 \sum_{u\ge0}|a_{j+u}|\le Cj^{-d},\qquad
 \sum_{k>m}|a_k|^2\le Cm^{-1-2d},\qquad j,m\ge1.
\end{equation}
Inoue--Kasahara define their AR coefficients by $-\Psi^{-1}$,
so their coefficients equal $-a_k$ in our convention.
For their condition (A2), the slow variation is the constant
$D(1)/\Gamma(d)$, and the AR constant agrees with (A2) because
\[
 -\frac{1}{D(1)\Gamma(-d)}
 =\frac{d\sin(\pi d)\Gamma(d)}{\pi D(1)}.
\]
This verifies the hypotheses of their Theorem 2.9 and
Proposition 3.2 of \cite{IK} without changing our definition of $a_k$.

Let $\phi_{m,j}$ be the coefficients of the one-step predictor
from $m$ past observations and let $\phi_j$ be their infinite-past
counterparts, so that
$\phi_j=-a_j/a_0$ and $a_0=D(0)^{-1}$.
To display the calculation behind \eqref{lm:eq:finite-predictor},
We use the deterministic kernel constants $f_k(0)$ of
\cite[Section 3]{IK}, which are unrelated to our spectral density $f$.
In our sign convention for the AR coefficients, the recursion for
$d_k(m,u)$ in \cite[Theorem 2.9 and Section 3]{IK} reads
\[
\begin{aligned}
 &d_0(m,u)=\mathbf1_{\{u=0\}},\\
 &d_1(m,u)=-\sum_{v\ge0}c_v a_{m+u+v},\\
 &d_{k+1}(m,u)=\sum_{v\ge0}d_1(m,u+v)d_k(m,v),
 \qquad k\ge1,
\end{aligned}
\]
for $m\ge1$ and $u\ge0$. Accounting for the opposite sign convention
for the AR coefficients, Theorem 2.9 of \cite{IK} gives
\[
\begin{aligned}
 \phi_{m,j}-\phi_j
 ={}&-c_0\sum_{q\ge1}\sum_{u\ge0}
        a_{j+u}\,d_{2q}(m+1,u)\\
 &-c_0\sum_{q\ge1}\sum_{u\ge0}
        a_{m+1-j+u}\,d_{2q-1}(m+1,u),
       \qquad 1\le j\le m,
\end{aligned}
\]
where $c_0=1/a_0$. Choose $\kappa>1$ with
$\xi:=\kappa\sin(\pi d)<1$, possible since $d<1/2$.
Proposition 3.2(i) and Lemma 3.1 of \cite{IK} give, uniformly
in $u\ge0$ and sufficiently large $m$,
\[
 0\le d_k(m+1,u)\le\frac{f_k(0)\xi^k}{m+1},
 \quad
 \sum_{q\ge1}f_{2q}(0)\xi^{2q}
   =\left(\frac{\arcsin\xi}{\pi}\right)^2,
 \quad
 \sum_{q\ge1}f_{2q-1}(0)\xi^{2q-1}
   =\frac{\arcsin\xi}{\pi}.
\]
Consequently, using \eqref{lm:eq:ar-tails} separately for the
odd and even correction terms,
\begin{equation}\label{lm:eq:finite-predictor}
\begin{aligned}
 |\phi_{m,j}-\phi_j|
 &\le\frac{C}{m+1}
 \left\{\sum_{u\ge0}|a_{j+u}|+
        \sum_{u\ge0}|a_{m+1-j+u}|\right\}\\
 &\le\frac{C}{m+1}
       \left\{j^{-d}+(m+1-j)^{-d}\right\},
       \qquad 1\le j\le m.
\end{aligned}
\end{equation}
Increasing $C$ accommodates the finitely many small $m$.
Since $2d<1$, the integral test yields
\[
\begin{aligned}
 \sum_{j=1}^m|\phi_{m,j}-\phi_j|^2
 &\le\frac{C}{(m+1)^2}
    \sum_{j=1}^m\{j^{-2d}+(m+1-j)^{-2d}\}\\
 &\le C(m+1)^{-1-2d},\\
 \sum_{j=1}^m|\phi_{m,j}-\phi_j|
 &\le\frac{C}{m+1}\sum_{j=1}^m j^{-d}
 \le C(m+1)^{-d}.
\end{aligned}
\]

It remains to handle the normalizations, including the $k=0$
innovation coefficient. Let $v_m$ and $v_\infty$ denote the
$m$-past and infinite-past one-step prediction-error variances.
The asymptotic $c_j=O((1+j)^{d-1})$ also implies
$|\Cov(X_0,X_k)|\le C(1+|k|)^{2d-1}$ by splitting
$\sum_{j\ge0}c_jc_{j+|k|}$ at $j=|k|$.
The infinite-past prediction error is orthogonal to all past
observations. Thus the truncated infinite-past predictor gives
\[
 0\le v_m-v_\infty
 \le\Var\left(\sum_{j>m}\phi_jX_{-j}\right)
 \le C\sum_{j,k>m}j^{-1-d}k^{-1-d}
                 (1+|j-k|)^{2d-1}.
\]
For $m<j\le k/2$, the inner sum is bounded by
$C m^{-d}k^{2d-1}$; for $k/2<j\le k$,
\[
 \sum_{k/2<j\le k}j^{-1-d}(1+k-j)^{2d-1}
 \le Ck^{-1-d}\sum_{v=0}^{k}(1+v)^{2d-1}
 \le Ck^{d-1}.
\]
Summing over $k>m$ and using symmetry therefore gives
\[
 v_m-v_\infty
 \le C\left\{m^{-d}\sum_{k>m}k^{d-2}
                 +\sum_{k>m}k^{-2}\right\}
 \le Cm^{-1}.
\]
Since $v_m\ge v_\infty>0$, it follows that
$|v_m^{-1/2}-v_\infty^{-1/2}|\le Cm^{-1}$.
For $m=t-1$, the innovation row is precisely
\[
 \ell_{t,0}=v_m^{-1/2},\qquad
 \ell_{t,j}=-v_m^{-1/2}\phi_{m,j}\ (1\le j\le m),
 \qquad \ell_{t,j}=0\ (j>m),
\]
whereas $a_0=v_\infty^{-1/2}$ and
$a_j=-v_\infty^{-1/2}\phi_j$ for $j\ge1$.
The preceding estimates, together with
$\sum_{j\ge1}|\phi_j|<\infty$, give
\[
\begin{aligned}
 \sum_{k\ge0}|\ell_{t,k}-a_k|^2
 &\le C\left\{m^{-2}
    +\sum_{j=1}^m|\phi_{m,j}-\phi_j|^2
    +\sum_{j>m}|\phi_j|^2\right\}
 \le C(1+m)^{-1-2d},\\
 \sum_{k\ge0}|\ell_{t,k}-a_k|
 &\le C\left\{m^{-1}
    +\sum_{j=1}^m|\phi_{m,j}-\phi_j|
    +\sum_{j>m}|\phi_j|\right\}
 \le C(1+m)^{-d}.
\end{aligned}
\]
Finally,
\[
 \sum_{t=r}^n\sum_{k\ge0}|\ell_{t,k}-a_k|^2
 \le C\sum_{t=r}^\infty t^{-1-2d}
 \le Cr^{-2d},
\]
which proves \eqref{lm:eq:row-error}.

\textbf{Step 2 (Derivative bounds and local covariance expansion).}
We establish part (ii). Let $\Gamma_0=\Gamma_n(\vartheta_0)$
and let $K$ be a sufficiently small closed ball centered at
$\vartheta_0$ and contained in the parameter space, such that
$|H-H_0|<1/8$ for every $\vartheta\in K$.
Since $f_{\vartheta_0}$ has a positive infimum,
\[
 \|L_n\|_{\op}^2
 =\|\Gamma_0^{-1}\|_{\op}\le C.
\]
This proves \eqref{lm:eq:whitening-op}.

For every multi-index $\beta\in\mathbb N_0^3$ with
$1\le|\beta|\le2$ and every $\epsilon>0$, the explicit
spectral representation gives, uniformly in $\vartheta\in K$,
\[
 |\partial_\vartheta^\beta f_\vartheta(\lambda)|
 \le C_\epsilon|\lambda|^{-(2H-1)-\epsilon},
 \qquad 0<|\lambda|\le\pi.
\]
Apply Theorem 3.3 of \cite{Cohen2013} with $p=2$ and
\[
 f_1=f_2=f_{\vartheta_0},
 \qquad
 g_1=g_2=\partial_\vartheta^\beta f_\vartheta.
\]
The corresponding spectral exponents are $2H_0-1$
and $2H-1$, respectively, and the required condition
\[
 2\bigl\{(2H-1)-(2H_0-1)\bigr\}
 =4(H-H_0)<1
\]
holds uniformly on $K$. Consequently,
\[
\begin{aligned}
 &\frac1n
 \|L_n\partial_\vartheta^\beta
          \Gamma_n(\vartheta)L_n^\top\|_{\F}^2\\
 &=
 \frac1n\tr\left[
 \left\{
 \Gamma_0^{-1}\partial_\vartheta^\beta
 \Gamma_n(\vartheta)
 \right\}^2
 \right]\\
 &=
 \frac1{2\pi}\int_{-\pi}^{\pi}
 \left(
 \frac{\partial_\vartheta^\beta f_\vartheta(\lambda)}
      {f_{\vartheta_0}(\lambda)}
 \right)^2\,d\lambda+o(1)
 \le C,
\end{aligned}
\]
where the remainder is uniform on $K$.
In particular,
\[
 \|A^Y_{n,a}\|_{\F}^2\le Cn,
 \qquad
 \sup_{\vartheta\in K}
 \|L_n\partial_{a_1}\partial_{a_2}
 \Gamma_n(\vartheta)L_n^\top\|_{\F}
 \le C\sqrt n.
\]
This proves \eqref{lm:eq:G1}.

Since $L_n\Gamma_0L_n^\top=\Id_n$,
Taylor's integral formula yields
\[
\begin{aligned}
 &K_n(h)-\Id_n
 -\frac1{\sqrt n}\sum_a h_aA^Y_{n,a}\\
 &=
 \frac1n\sum_{a_1,a_2}h_{a_1}h_{a_2}
 \int_0^1(1-t)
 L_n\partial_{a_1}\partial_{a_2}
 \Gamma_n(\vartheta_0+th/\sqrt n)
 L_n^\top\,dt.
\end{aligned}
\]
Hence
\[
\begin{aligned}
 &\sup_{\|h\|\le M}
 \left\|K_n(h)-\Id_n
 -\frac1{\sqrt n}\sum_a h_aA^Y_{n,a}
 \right\|_{\F}\\
 &\le
 \frac{C_M}{n}
 \max_{a_1,a_2}\sup_{\vartheta\in K}
 \|L_n\partial_{a_1}\partial_{a_2}
 \Gamma_n(\vartheta)L_n^\top\|_{\F}\\
 &\le C_M n^{-1/2}.
\end{aligned}
\]
This proves \eqref{lm:eq:local-Taylor}.

It remains to control $\|A^Y_{n,a}\|_{\op}$.
The spectral representation gives
\[
 |\partial_a f_{\vartheta_0}(\lambda)|
 \le C|\lambda|^{-(2H_0-1)}
       (1+|\log|\lambda||).
\]
Thus, for every sufficiently small $\delta>0$,
\[
 \delta|\partial_a f_{\vartheta_0}(\lambda)|
 \le C|\lambda|^{-(2H_0-1)-\delta},
\]
where $C$ is independent of $\delta$.
Moreover,
\[
 -T_n(|\partial_a f_{\vartheta_0}|)
 \preceq
 \partial_a\Gamma_n(\vartheta_0)
 \preceq
 T_n(|\partial_a f_{\vartheta_0}|).
\]
Applying Lemma 3.1 and Remark 3.2 of
\cite{Cohen2013} with
$f=f_{\vartheta_0}$ and
$g=\delta|\partial_a f_{\vartheta_0}|$, we obtain
\[
\begin{aligned}
 \|A^Y_{n,a}\|_{\op}
 &\le
 \|L_nT_n(|\partial_a f_{\vartheta_0}|)
 L_n^\top\|_{\op}\\
 &=\frac1\delta
 \left\|
 \Gamma_0^{-1/2}
 T_n(\delta|\partial_a f_{\vartheta_0}|)
 \Gamma_0^{-1/2}
 \right\|_{\op}\\
 &\le C\delta^{-1}n^\delta.
\end{aligned}
\]
Taking $\delta=(1+\log n)^{-1}$ gives
\[
 \|A^Y_{n,a}\|_{\op}\le C(1+\log n).
\]
Combining this estimate with the Taylor remainder bound,
we conclude that
\[
\begin{aligned}
 \sup_{\|h\|\le M}\|K_n(h)-\Id_n\|_{\op}
 &\le
 \frac{C_M}{\sqrt n}
 \max_a\|A^Y_{n,a}\|_{\op}
 +C_Mn^{-1/2}\\
 &\le C_M\frac{1+\log n}{\sqrt n}.
\end{aligned}
\]
This proves \eqref{lm:eq:G3} and completes part (ii).

\textbf{Step 3 (Finite--infinite innovation matrix comparison).}
We establish part (iii). In $\mathcal H=L^2(f_{\vartheta_0}(\lambda)d\lambda/(2\pi))$,
define
\[
 e_t(\lambda)=\sum_{k=0}^{t-1}\ell_{t,k}e^{i(t-k)\lambda},
 \qquad
 e_t^\infty(\lambda)=\sum_{k=0}^{\infty}a_ke^{i(t-k)\lambda}.
\]
By the row estimates in Step 1 and Parseval's identity,
\[
\begin{aligned}
 \|e_t-e_t^\infty\|_\infty
 &\le \sum_{k\ge0}|\ell_{t,k}-a_k|
 \le Ct^{-d},\\
 \frac{1}{2\pi}\int_{-\pi}^{\pi}
 |e_t-e_t^\infty|^2\,d\lambda
 &=\sum_{k\ge0}|\ell_{t,k}-a_k|^2
 \le Ct^{-1-2d}.
\end{aligned}
\]
Each system is orthonormal.
The matrices $A^Y_{n,a}$ and $T_n(s_a)$ are their respective Gram matrices
with multiplier $s_a$. Two Bessel estimates give
\[
 \|A^Y_{n,a}-T_n(s_a)\|_\F^2
 \le4\sum_{t=1}^n\|s_a(e_t-e_t^\infty)\|_\mathcal H^2.
\]
For $a=H$, $f_{\vartheta_0}(\lambda)\le C|\lambda|^{-2d}$ and
$|s_H(\lambda)|\le C(1+|\log|\lambda||)$.

Split the spectral integral at $|\lambda|=t^{-1}$.
The low and high parts are each at most
$Ct^{-1}(1+\log t)^2$, hence summing proves
\eqref{lm:eq:G2}. The bounded multiplier $s_\alpha$
gives \eqref{lm:eq:G2-alpha}.
Finally, $\partial_\eta f_\vartheta=f_\vartheta$ implies
$s_\eta\equiv1$ and $\partial_\eta\Gamma_n(\vartheta)
=\Gamma_n(\vartheta)$. Thus
\[
 A^Y_{n,\eta}
 =L_n\Gamma_n(\vartheta_0)L_n^\top=\Id_n,
\]
which proves \eqref{lm:eq:G2-eta}.

\textbf{Step 4 (Fourier coefficients and the local Toeplitz expansion).}
We establish part (iv). By \eqref{lm:eq:G2-eta},
\[
 \widehat{s}_\eta(k)=\mathbf1_{\{k=0\}}.
\]
For $\alpha$, the AR factor yields
\[
\begin{aligned}
 s_\alpha(\lambda)
 &=-\left.\partial_\alpha\log|1-\alpha e^{-i\lambda}|^2
                      \right|_{\alpha=\alpha_0}\\
 &=\frac{e^{-i\lambda}}{1-\alpha_0e^{-i\lambda}}
   +\frac{e^{i\lambda}}{1-\alpha_0e^{i\lambda}}\\
 &=\sum_{m=1}^\infty\alpha_0^{m-1}
                         (e^{im\lambda}+e^{-im\lambda}),
\end{aligned}
\]
where the geometric series converge absolutely since $|\alpha_0|<1$.
Hence
\begin{equation}\label{lm:eq:fourier-alpha-detail}
 \widehat s_\alpha(0)=0,\qquad
 \widehat s_\alpha(k)=\alpha_0^{|k|-1},\quad k\ne0.
\end{equation}

For $H$ we use the same factorization as in Step 1, now for
parameters in a neighborhood of $\vartheta_0$:
\[
 f_\vartheta(\lambda)
 =|1-e^{-i\lambda}|^{-(2H-1)}g_\vartheta(\lambda),
 \qquad g_{\vartheta_0}=g.
\]
The explicit separated-alias expression in Step 1, with $d$
replaced by $H-1/2$, shows that, for every fixed
$\gamma<2d$ and a sufficiently small neighborhood,
$\partial_H\log g_\vartheta|_{\vartheta_0}\in
C^{2,\gamma}(\mathbb T)$: differentiating the alias term
produces at worst $|\lambda|^{2+2d}\log|\lambda|$,
whose second derivative is $O(|\lambda|^{2d}(1+|\log|\lambda||))$.
Consequently
\[
 s_H(\lambda)=-2\log|1-e^{-i\lambda}|
 +\left.\partial_H\log g_\vartheta(\lambda)\right|_{\vartheta_0}.
\]
The elementary Fourier series
\[
 -\log|1-e^{-i\lambda}|
 =\sum_{m=1}^\infty\frac{\cos(m\lambda)}m
 \quad\text{in }L^2[-\pi,\pi]
\]
and Fourier decay of a $C^{2,\gamma}$ function give
\begin{equation}\label{lm:eq:fourier-H-detail}
 \widehat s_H(k)
 =\frac1{|k|}+O(|k|^{-2-\gamma}),\qquad k\ne0.
\end{equation}
Equations \eqref{lm:eq:fourier-alpha-detail} and
\eqref{lm:eq:fourier-H-detail} imply \eqref{lm:eq:s-Fourier}.

We next establish \eqref{lm:eq:Toeplitz-Taylor}
and \eqref{lm:eq:G4}. Put
$\delta_n=n^{-1/2}$ for this calculation. The factorization above
implies, uniformly for $\|h\|\le M$ and $0<|\lambda|\le\pi$,
\[
 |s_a(\lambda)|\le C(1+|\log|\lambda||),\qquad
 \sup_{0\le t\le1}
 \left|\partial_{a_1}\partial_{a_2}\log f_{\vartheta_0+t\delta_nh}(\lambda)\right|
 \le C_M.
\]
The singular term $-(2H-1)\log|1-e^{-i\lambda}|$
is \emph{linear} in $H$, which is why the second parameter
derivatives are bounded. Taylor's formula therefore gives
\[
 \log r_{n,h}(\lambda)
 =\delta_n\sum_a h_as_a(\lambda)+\epsilon_{n,h}(\lambda),
 \qquad |\epsilon_{n,h}(\lambda)|\le C_Mn^{-1}.
\]
Using $|e^x-1-x|\le\frac12x^2e^{|x|}$, we obtain
\[
\begin{aligned}
 r_{n,h}(\lambda)
 &=1+\delta_n\sum_a h_as_a(\lambda)+\rho_{n,h}(\lambda),\\
 |\rho_{n,h}(\lambda)|
 &\le \frac{C_M}{n}
 (1+|\log|\lambda||)^2
 (1\wedge|\lambda|)^{-C_M/\sqrt n}.
\end{aligned}
\]
For sufficiently large $n$, $2C_M/\sqrt n<1/2$; hence
\[
\begin{aligned}
 \sup_{\|h\|\le M}\|\rho_{n,h}\|_{L^2[-\pi,\pi]}^2
 &\le\frac{C_M}{n^2}
  \int_0^\pi(1+|\log\lambda|)^4
                       \lambda^{-2C_M/\sqrt n}\,d\lambda\\
 &\le\frac{C_M}{n^2}.
\end{aligned}
\]
With the Toeplitz convention of Section~3.1,
$\widehat\rho_{n,h}(k)=(2\pi)^{-1}
 \int_{-\pi}^{\pi}e^{ik\lambda}\rho_{n,h}(\lambda)\,d\lambda$,
so Parseval gives
\[
\begin{aligned}
 \|T_n(\rho_{n,h})\|_\F^2
 &=\sum_{|k|<n}(n-|k|)|\widehat\rho_{n,h}(k)|^2\\
 &\le n\sum_{k\in\mathbb Z}|\widehat\rho_{n,h}(k)|^2
  =\frac n{2\pi}\int_{-\pi}^{\pi}|\rho_{n,h}(\lambda)|^2\,d\lambda
 \le\frac{C_M}{n}.
\end{aligned}
\]
This proves \eqref{lm:eq:Toeplitz-Taylor}.
Finally $T_n(1)=\Id_n$ and linearity give the exact decomposition
\[
\begin{aligned}
 K_n(h)-T_n(r_{n,h})
 ={}&\left\{K_n(h)-\Id_n-
       \frac1{\sqrt n}\sum_a h_aA^Y_{n,a}\right\}\\
 &+\frac1{\sqrt n}\sum_a h_a
              \{A^Y_{n,a}-T_n(s_a)\}-T_n(\rho_{n,h}).
\end{aligned}
\]
By \eqref{lm:eq:local-Taylor}, the first term has Frobenius norm
$O_M(n^{-1/2})$. By \eqref{lm:eq:G2},
\eqref{lm:eq:G2-alpha} and \eqref{lm:eq:G2-eta},
the second term has Frobenius norm
$O_M((1+\log n)^{3/2}n^{-1/2})$. The third term has
Frobenius norm $O_M(n^{-1/2})$ by \eqref{lm:eq:Toeplitz-Taylor}.
Therefore
\[
 \sup_{\|h\|\le M}\|K_n(h)-T_n(r_{n,h})\|_\F
 \le C_M\frac{(1+\log n)^{3/2}}{\sqrt n},
\]
as required in \eqref{lm:eq:G4}.
\end{proof}

\begin{lemma}\label{lm:lem:root}
Let $\widetilde Y=G_\vartheta+V\in\mathbb R^N$,
where $G_\vartheta$ is a centered Gaussian vector with
positive definite covariance $K(\vartheta)$ and $V$ is
independent of $G_\vartheta$ with a parameter-independent
distribution. Denote the density of $\widetilde Y$ by
$p_\vartheta$. If, for every pair of parameter indices $a_1,a_2$, the Gaussian complete-data
score $T_{a_1}$ and its derivative satisfy, uniformly in a local neighborhood,
\[
 \E_\vartheta|T_{a_1}|^4\le CN^2,
 \qquad\E_\vartheta|\partial_{a_2} T_{a_1}|^2\le CN^2,
\]
then the marginal density satisfies
\begin{equation}\label{lm:eq:root2}
 \sup_\vartheta\norm{\partial_{a_1}\partial_{a_2}\sqrt{p_\vartheta}}_2\le CN.
\end{equation}
The conclusion is valid uniformly for every intermediate auxiliary
block experiment built by independent copying of the $\psi$ sources.
\end{lemma}
\begin{proof}
Write $p=p_\vartheta$ and $S_{a_1}=\E_\vartheta[T_{a_1}\mid\widetilde Y]$. Differentiation of the Gaussian
complete-data likelihood under the parameter-independent additive
channel yields the exact identities
\[
\begin{aligned}
 \partial_{a_1}\sqrt p
 &=\tfrac12\sqrt p\,\E_\vartheta[T_{a_1}\mid\widetilde Y],\\
 \partial_{a_1}\partial_{a_2}\sqrt p
 &=\tfrac12\sqrt p\,\E_\vartheta[T_{a_1}T_{a_2}+\partial_{a_2}T_{a_1}\mid\widetilde Y]\\
 &\quad-\tfrac14\sqrt p\,\E_\vartheta[T_{a_1}\mid\widetilde Y]\E_\vartheta[T_{a_2}\mid\widetilde Y].
\end{aligned}
\]
By conditional Jensen and Cauchy--Schwarz,
\[
 \norm{\partial_{a_1}\partial_{a_2}\sqrt p}_2
 \le\tfrac12\norm{T_{a_1}T_{a_2}+\partial_{a_2}T_{a_1}}_2
 +\tfrac14(\E T_{a_1}^4\E T_{a_2}^4)^{1/4}\le CN.
\]
For a Gaussian covariance parameter, $T_{a_1}$ is a centered quadratic
form and $\partial_{a_2}T_{a_1}$ is a quadratic form plus a trace term.
Gaussian hypercontractivity together with Frobenius relative-derivative
bounds proves the moment hypotheses. All independent-copy noise
constructions remain parameter-independent Markov kernels and hence
require no posterior derivative assumptions.
\end{proof}

\begin{lemma}\label{lm:lem:hell-to-I}
Let $p_\vartheta,q_\vartheta$ be densities of probability measures
$P_\vartheta,Q_\vartheta$ on the same space and suppose,
in a neighborhood of radius $M/\sqrt N$, for all parameter indices $a_1,a_2$, that
\[
 \sup_\vartheta\Hel(P_\vartheta,Q_\vartheta)
 \le\epsilon_N=o(1),\qquad
 \sup_\vartheta\left(\norm{\partial_{a_1}\partial_{a_2}\sqrt{p_\vartheta}}_2+
 \norm{\partial_{a_1}\partial_{a_2}\sqrt{q_\vartheta}}_2\right)\le CN.
\]
If both information matrices are $O(N)$, then
\begin{equation}\label{lm:eq:derivative-transfer}
 N^{-1/2}\norm{\partial_{a_1}\sqrt{p_{\vartheta_0}}-
 \partial_{a_1}\sqrt{q_{\vartheta_0}}}_2\le C\sqrt{\epsilon_N},
 \quad N^{-1}\norm{\cI(p_{\vartheta_0})-\cI(q_{\vartheta_0})}
 \le C\sqrt{\epsilon_N}.
\end{equation}
\end{lemma}
\begin{proof}
Take a symmetric difference quotient in the $a_1$ coordinate at
$t=\sqrt{\epsilon_N/N}$. The derivative difference is at most
$C(\epsilon_N/t+Nt)$. The information identity
$\cI_{a_1,a_2}(p)=4\langle\partial_{a_1}\sqrt p,
\partial_{a_2}\sqrt p\rangle$ and Cauchy--Schwarz prove the second bound.
\end{proof}

\begin{lemma}
\label{lm:lem:mix}
Let $V,\widetilde V$ admit a coupling in $\R^m$ and let
$G\sim N(0,K)$ and $\widetilde G\sim N(0,D)$ be independent
of their respective shifts. If
$cI_m\preceq K,D\preceq CI_m$, then
\begin{equation}\label{lm:eq:mix}
 \Hel^2\bigl(\mathcal L(G+V),\mathcal L(\widetilde G+\widetilde V)\bigr)
 \le C_{c,C}\bigl(\norm{K-D}_{\F}^2+
 \E\norm{V-\widetilde V}^2\bigr).
\end{equation}
\end{lemma}
\begin{proof}
Use the coupling law of $(V,\widetilde V)$ as a common
latent law in both experiments. Conditional on the latent variables,
the observed distributions are $N(V,K)$ and
$N(\widetilde V,D)$. Thus the data-processing inequality gives
\[
 \KL(P\|Q)\le\frac12\Bigl[\operatorname{tr}(D^{-1}K)-m
 -\log\det(D^{-1}K)+
 \E(V-\widetilde V)^\top D^{-1}(V-\widetilde V)\Bigr].
\]
On a compact positive spectral interval,
$\operatorname{tr}(D^{-1}K)-m-\log\det(D^{-1}K)
\le C_{c,C}\norm{K-D}_{\F}^2$.
Since $\Hel^2(P,Q)\le\KL(P\|Q)$ under our convention,
\eqref{lm:eq:mix} follows.
\end{proof}

\subsection{Independent-block approximation and boundary treatment}\label{lm:sec:copy}
Choose integers $b=b_n$, $g=g_n$ with $b\to\infty$,
$g\to\infty$, $g/b\to0$, and $b/n\to0$.
Use the retained and deleted index sets $I(R)$ and $J(R)$
from the periodic deletion rule in Section~\ref{sec:block},
with these $b,g$, and write $I=I(R)$ and $J=J(R)$.
To avoid replacing the first few finite-predictor rows by their
infinite-past limits, choose the first \emph{entire} length-$g$ gap
whose left endpoint is at least $b+1$. Put all retained coordinates
before this gap into one initial group $B_0$ and retain their
\emph{exact} finite-sample Gaussian covariance and noise filter.
Then $\max B_0\le 2b+g$ (when $B_0$ is nonempty).
The initial group $B_0$ need not consist of consecutive indices:
any earlier deleted coordinates remain deleted. For sufficiently large $n$,
$B_0$ is nonempty since $g<b$. As in Section~\ref{sec:block}, let
$M_n=M_n(R)$ be the total number of nonempty retained groups after
this initial merging, including $B_0$. Then
\[
 I=\bigcup_{j=0}^{M_n-1}B_j,
 \qquad M_n=\frac{n}{b+g}+O(1)\sim\frac nb,
\]
uniformly in $R$. Every subsequent retained group $B_j$,
$1\le j\le M_n-1$, starts at $s_j\ge b+g+1$, is separated from
the preceding group by a gap of length $g$, and has length $\ell_j\le b$;
only the final group may be shorter than $b$.

For any block length $b$, define the stationary auxiliary family at
parameter $\vartheta$ as the law of the sum of a centered Gaussian vector
with covariance $T_b(f_\vartheta/f_{\vartheta_0})$ and an independent
noise vector $(\sum_{k\ge0}a_k\psi_{t-k})_{t=1}^b$, with the coefficients
$a_k$ fixed at $\vartheta_0$. Write $q_{b,\vartheta}$ for its density.
At $\vartheta_0$ the observation is $Y^\infty_{1:b}$, where
$Y_t^\infty=\zeta_t+\sum_{k\ge0}a_k\psi_{t-k}$ and the $\zeta_t$ are
independent standard Gaussians, independent of the noise.
The stationary auxiliary block score and its information are defined by
\[
 S^Q_{b,\vartheta}
 =\left.\nabla_\vartheta\log q_{b,\vartheta}(Y^\infty_{1:b})\right|_{\vartheta=\vartheta_0},
 \qquad
 \mathcal J_b=\E\big[S^Q_{b,\vartheta}(S^Q_{b,\vartheta})^\top\big],
\]
where the expectation is under this stationary auxiliary law at
$\vartheta_0$. Thus $\mathcal J_b$ is information for the original
covariance parameter, not for $h$.

The genuine retained experiment $P_{n,I,h}$ was defined above.
The auxiliary experiment $Q_{n,I,h}$ has independent groups:
\begin{itemize}
\item $B_0$ has its exact finite-sample marginal distribution
      under $P_{n,I,h}$;
\item for $1\le j\le M_n-1$, the Gaussian component has covariance
      $T_{\ell_j}(r_{n,h})$ and the non-Gaussian component has
      the exact stationary block law of
      $\sum_{k\ge0}a_k\psi_{t-k}$, with independent copies
      of the source sequence for distinct groups.
\end{itemize}
Write $q_{B_j,h}$ for the density of the $j$th auxiliary block
specified above. For $j\ge1$ the density of the $j$th
auxiliary group is $q_{B_j,h}(y_{B_j})=q_{\ell_j,\vartheta_n(h)}(y_{B_j})$,
with its coordinates ordered increasingly. Thus $q_{I,h}(y_I)=\prod_{j=0}^{M_n-1} q_{B_j,h}(y_{B_j})$
for the density of $Q_{n,I,h}$. At $h=0$ all auxiliary Gaussian
covariance blocks are identity matrices. The noise distribution is
parameter-free.

\begin{theorem}[Uniform local Hellinger comparison]
\label{lm:thm:comparison}
For every fixed $M<\infty$, uniformly over $R$ and $\|h\|\le M$,
\begin{equation}\label{lm:eq:final-hellinger}
\begin{aligned}
 \Hel(P_{n,I(R),h},Q_{n,I(R),h})\le C_M\Biggl[
 &b^{-d}+\left(\frac nb\right)^{1/2}g^{-d}\\
 &+\frac{(1+\log n)^{3/2}}{\sqrt n}
 +\left(\frac{\log(1+b/g)}b\right)^{1/2}\Biggr].
\end{aligned}
\end{equation}
In particular, let $\beta=2d=2H_0-1\in(0,1)$ and choose
\begin{equation}\label{lm:eq:choice}
 b_n=\lfloor n^{1-\beta/24}\rfloor,\qquad
 g_n=\lfloor n^{1/6}\rfloor,
\end{equation}
\begin{equation}\label{lm:eq:rate}
 \sup_{\|h\|\le M}\Hel(P_{n,I(R),h},Q_{n,I(R),h})
 =O(n^{-\beta/16})=o(1)
\end{equation}
uniformly in $R$.
\end{theorem}

\begin{proof}
%\textbf{Step 1 (finite and stationary noise filters).}
Write $V_I=(L_n\psi)_I$ for the non-Gaussian shift in the
whitened observations. The two-sided iid sequence
$(\psi_t)_{t\in\mathbb Z}$ is already specified in
\eqref{eq:model}. For $t\in B_j$, $1\le j\le M_n-1$,
put
\[
 V_t^\infty=\sum_{k=0}^\infty a_k\psi_{t-k}.
\]
Since $s_j\ge b$ for $1\le j\le M_n-1$, the finite-to-infinite row
bound \eqref{lm:eq:row-error} gives
\begin{equation}\label{lm:eq:filter-error}
\begin{aligned}
 \E\sum_{j=1}^{M_n-1}\sum_{t\in B_j}|(L_n\psi)_t-V_t^\infty|^2
 &=\tau^2\sum_{j=1}^{M_n-1}\sum_{t\in B_j}
      \sum_{k\ge0}|\ell_{t,k}-a_k|^2\\
 &\le C\sum_{t=b}^{n}\sum_{k\ge0}|\ell_{t,k}-a_k|^2
 \le Cb^{-2d}.
\end{aligned}
\end{equation}
The noise on $B_0$ is left unchanged.

%\textbf{Step 2 (independent copies of the remote sources).}
For each $1\le j\le M_n-1$, let $(\psi_t^{(j)})_{t\in\mathbb Z}$ be
an iid sequence with the same law as $(\psi_t)_{t\in\mathbb Z}$.
All these sequences are mutually independent and independent of
the original noise and the Gaussian component. For
$t=s_j+u$, $0\le u<\ell_j$, define
\[
 \widetilde V_{s_j+u}
 =\sum_{k=0}^{u+g-1}a_k\psi_{s_j+u-k}
  +\sum_{k=u+g}^\infty a_k\psi_{s_j+u-k}^{(j)},
 \qquad \widetilde V_{B_0}=(L_n\psi)_{B_0}.
\]
For a fixed $j$, the first sum uses original sources with indices
at least $s_j-g+1$ and the second uses group-specific sources
with smaller indices. Together they form one iid two-sided input
sequence. Consequently,
\[
 \mathcal L(\widetilde V_{B_j})=\mathcal L(V^\infty_{B_j}),
 \qquad 1\le j\le M_n-1.
\]
Because successive retained groups are separated by at least
$g$ deleted indices, the original-source sets used by distinct
groups are disjoint and do not meet those used on $B_0$.
The copied sources are independent across groups. Thus
$\widetilde V_{B_0},\ldots,\widetilde V_{B_{M_n-1}}$ are independent.
Moreover,
\begin{equation}\label{lm:eq:source-error}
\begin{aligned}
 &\E\sum_{j=1}^{M_n-1}\sum_{u=0}^{\ell_j-1}
 |V_{s_j+u}^\infty-\widetilde V_{s_j+u}|^2\\
 &\quad=2\tau^2\sum_{j=1}^{M_n-1}\sum_{u=0}^{\ell_j-1}
       \sum_{k\ge u+g}a_k^2
 \le C\frac nb\sum_{u=0}^{b-1}(g+u)^{-1-2d}
 \le C\frac nb g^{-2d}.
\end{aligned}
\end{equation}
Combining \eqref{lm:eq:filter-error} and
\eqref{lm:eq:source-error}, we obtain the coupling bound
\begin{equation}\label{lm:eq:total-shift}
 \E\|V_I-\widetilde V_I\|^2
 \le C\left(b^{-2d}+\frac nb g^{-2d}\right).
\end{equation}

%\textbf{Step 3 (Gaussian covariance comparison).}
The original Gaussian covariance on $I=I(R)$ is
$K_n(h)_{I,I}$. Let $D_{n,I}(h)$ be block diagonal, with
$K_n(h)_{B_0,B_0}$ on $B_0$ and
$T_{\ell_j}(r_{n,h})$ on $B_j$, $1\le j\le M_n-1$.
By \eqref{lm:eq:s-Fourier} and the separation of the groups,
\begin{equation}\label{lm:eq:off-toeplitz}
\begin{aligned}
 \|\Off(T_n(s_a)_{I,I})\|_{\F}^2
 &\le C\frac nb\sum_{u=0}^{Cb}
                  \sum_{k\ge g+u}(1+k)^{-2}\\
 &\le C\frac nb\log(1+b/g).
\end{aligned}
\end{equation}
Here the possible initial group $B_0$ has size $O(b)$;
entries internal to $B_0$ are not removed.
By part (iv) of Lemma~\ref{lm:lem:allG}, in particular
\eqref{lm:eq:Toeplitz-Taylor},
\[
 r_{n,h}=1+\frac1{\sqrt n}\sum_a h_as_a+\rho_{n,h},
 \qquad \|T_n(\rho_{n,h})\|_{\F}
 \le C_Mn^{-1/2}.
\]
Since the identity matrix has no off-block entries,
\[
 \sup_{\|h\|\le M}
 \|\Off(T_n(r_{n,h})_{I,I})\|_{\F}
 \le C_M\left[
  \left(\frac{\log(1+b/g)}b\right)^{1/2}
  +n^{-1/2}\right].
\]
The principal-submatrix and within-block differences are bounded
by \eqref{lm:eq:G4}. Because the covariance on $B_0$ is kept
exactly, the triangle inequality gives
\begin{equation}\label{lm:eq:total-cov}
 \sup_{\|h\|\le M}
 \|K_n(h)_{I,I}-D_{n,I}(h)\|_{\F}
 \le C_M\left[
 \frac{(1+\log n)^{3/2}}{\sqrt n}
 +\left(\frac{\log(1+b/g)}b\right)^{1/2}
 \right].
\end{equation}

%\textbf{Step 4 (Hellinger comparison).}
By \eqref{lm:eq:G3},
\[
 \sup_{\|h\|\le M}\|K_n(h)_{I,I}-\Id_{|I|}\|_{\op}
 \le C_M\frac{1+\log n}{\sqrt n}=o(1).
\]
Furthermore, by \eqref{lm:eq:total-cov},
\[
 \sup_{\|h\|\le M}\|D_{n,I}(h)-\Id_{|I|}\|_{\op}
 \le \sup_{\|h\|\le M}\|D_{n,I}(h)-K_n(h)_{I,I}\|_{\F}
 +o(1)=o(1),
\]
where $\log(1+b/g)/b\to0$ follows from $b\to\infty$.
Thus both covariance matrices have spectra in $[1/2,2]$
for all sufficiently large $n$, uniformly in $R$ and $\|h\|\le M$.
The Gaussian components are independent of their respective
non-Gaussian shifts, so Lemma~\ref{lm:lem:mix} applies to the
coupling in \eqref{lm:eq:total-shift}:
\[
 \Hel^2(P_{n,I,h},Q_{n,I,h})
 \le C_M\left(
   \|K_n(h)_{I,I}-D_{n,I}(h)\|_{\F}^2
   +\E\|V_I-\widetilde V_I\|^2
 \right).
\]
Equations \eqref{lm:eq:total-shift} and
\eqref{lm:eq:total-cov}, followed by taking square roots,
yield \eqref{lm:eq:final-hellinger}.

%\textbf{Step 5 (rate).}
With the choice \eqref{lm:eq:choice},
\[
 \left(\frac nb\right)^{1/2}g^{-d}
 =O(n^{\beta/48-\beta/12})=O(n^{-\beta/16}),
\]
while
\[
 b^{-d}+\frac{(1+\log n)^{3/2}}{\sqrt n}
 +\left(\frac{\log(1+b/g)}b\right)^{1/2}
 =o(n^{-\beta/16}).
\]
This proves \eqref{lm:eq:rate}.
\end{proof}

%\begin{remark}[The exact scope]
%The theorem establishes a local Hellinger comparison for the
%retained experiments; it does \emph{not} by itself prove Fisher
%information convergence, original-score equivalence, or LAN for
%$(\alpha,\eta,H)$. Those conclusions additionally require the
%score-deletion, square-root-density differentiability and
%independent-block LAN steps. The deterministic estimates
%\eqref{lm:eq:row-error} and \eqref{lm:eq:G4} are explicitly
%identified to prevent an unverified matrix step from being mistaken
%for a probabilistic comparison theorem.
%\end{remark}
\subsection{Deletion bounds and the limiting covariance information}

\begin{lemma}
\label{lm:lem:deletion}
Let $I=I(R)$ and $J=J(R)$ be the periodically retained and deleted
index sets with uniformly random phase $R$. Write $\delta=g/(b+g)$
and let
$S_{n,I,\vartheta}=\mathbb E_0[S_{n,\vartheta}\mid Y_I]$.
Then
\begin{equation}\label{lm:eq:delete}
 \mathbb E_R\mathbb E_0
 \|S_{n,\vartheta}-S_{n,I,\vartheta}\|^2
 \le Cn^2\delta^{3/2}.
\end{equation}
Moreover, for every fixed local $h$, put
$\Lambda_n(h)=p^Y_{n,h}(Y)/p^Y_{n,0}(Y)$.
For all sufficiently large $n$,
\begin{equation}\label{lm:eq:LR-delete}
 \mathbb E_R\mathbb E_0
 |\Lambda_n(h)-\mathbb E_0(\Lambda_n(h)\mid Y_I)|^2
 \le C_hn\delta^{3/2}.
\end{equation}
\end{lemma}
\begin{proof}\label{lem deletion proof}
All expectations and conditional distributions in the proof are taken
at $\vartheta_0$, with $\mu=\mu_0$. For each fixed phase $R$, write
$I=I(R)$ and $J=J(R)$; the phase is independent of $Y$.

Write $V=L_n\psi$ and denote its density by $q_V$.
By \eqref{eq:q-derivatives}, $q$ is log-concave. Since $L_n$ is
invertible, $q_V$ is log-concave as well. The conditional density of
$\zeta$ given $Y=y$ is proportional to
\[
 \exp(-\|z\|^2/2)q_V(y-z).
\]
Since $q_V$ is log-concave, its negative log-density has Hessian 
\[
 \Id_n-\nabla_z^2\log q_V(y-z)
 \succeq\Id_n.
\]
Hence, by the Brascamp--Lieb inequality, for every differentiable
function $\Phi$ of $\zeta$ with the required square-integrability,
\[
 \operatorname{\Var}_0(\zeta\mid Y)\preceq\Id_n,
 \qquad
 \Var_0(\Phi(\zeta)\mid Y)
 \le\E_0[\|\nabla_z\Phi(\zeta)\|^2\mid Y].
\]
For $F(Y)=\E_0[\Phi(\zeta)\mid Y]$, by differentiation,
\[
 \nabla_YF(Y)=\E_0[\nabla_z\Phi(\zeta)\mid Y]
       -\operatorname{Cov}_0(\Phi(\zeta),\zeta\mid Y).
\]
For the two functions $\Phi$ used below, differentiation under the
integral is justified because the differentiated Gaussian kernels
are polynomials times Gaussian densities. By conditional
Cauchy--Schwarz, for every unit vector $v$,
\[
\begin{aligned}
 |\operatorname{Cov}_0(\Phi(\zeta),v^\top\zeta\mid Y)|^2
 &\le\Var_0(\Phi(\zeta)\mid Y)\,
       v^\top\operatorname{Var}_0(\zeta\mid Y)v\\
 &\le\E_0[\|\nabla_z\Phi(\zeta)\|^2\mid Y].
\end{aligned}
\]
Taking the supremum over unit vectors and applying conditional Jensen,
we obtain
\[
\begin{aligned}
 \|\nabla_YF(Y)\|^2
 &\le 2\|\E_0[\nabla_z\Phi(\zeta)\mid Y]\|^2
      +2\|\operatorname{Cov}_0(\Phi(\zeta),\zeta\mid Y)\|^2\\
 &\le 4\E_0[\|\nabla_z\Phi(\zeta)\|^2\mid Y].
\end{aligned}
\]
In particular,
\[
 \E_0\|\nabla_YF(Y)\|^4
 \le16\E_0\|\nabla_z\Phi(\zeta)\|^4.
\]

The distribution of $Y=\zeta+V$ is log-concave by convolution,
and the conditional distribution of $Y_J$ given $Y_I$ is log-concave.
For a log-concave law with finite second moment, the Poincar\'e
constant is bounded by a universal constant times its total
variance (\cite[Theorem~1.2 and (1.8)]{Bobkov}). Thus, for a
scalar differentiable function $F$ with finite second moment and
$\E_0\|\nabla_Y F(Y)\|^4<\infty$,
\[
\begin{aligned}
 \Var_0(F(Y)\mid Y_I)
 &\le C\E_0[\|Y_J-\E_0(Y_J\mid Y_I)\|^2\mid Y_I]\,
         \E_0[\|\nabla_JF(Y)\|^2\mid Y_I]\\
 &\le C\E_0[\|Y_J\|^2\mid Y_I]\,
         \E_0[\|\nabla_JF(Y)\|^2\mid Y_I].
\end{aligned}
\]
By Cauchy--Schwarz and conditional Jensen,
\[
\begin{aligned}
 \E_0|F(Y)-\E_0(F(Y)\mid Y_I)|^2
 &=\E_0\Var_0(F(Y)\mid Y_I)\\
 &\le C(\E_0\|Y_J\|^4)^{1/2}
         (\E_0\|\nabla_JF(Y)\|^4)^{1/2}.
\end{aligned}
\]
To bound the first factor, use the innovation representation
\eqref{lm:eq:Y} and \eqref{lm:eq:whitening-op}:
\[
 Y_t=\zeta_t+\sum_{k=0}^{t-1}\ell_{t,k}\psi_{t-k},
 \qquad
 \sum_{k=0}^{t-1}\ell_{t,k}^2\le\|L_n\|_{\op}^2\le C.
\]
Since the $\psi_t$ are centered iid variables with finite fourth
moment, independence gives
\[
 \E_0\left|\sum_{k=0}^{t-1}\ell_{t,k}\psi_{t-k}\right|^4
 \le C\left(\sum_{k=0}^{t-1}\ell_{t,k}^2\right)^2\le C.
\]
As $\zeta_t\sim N(0,1)$, it follows that
$\sup_{n\ge1}\max_{1\le t\le n}\E_0|Y_t|^4\le C$. Consequently,
\[
 \E_0\|Y_J\|^4
 =\E_0\left(\sum_{t\in J}Y_t^2\right)^2
 \le |J|\sum_{t\in J}\E_0Y_t^4
 \le C|J|^2\le Cn^2\delta^2.
\]
Here $|J|\le Cn\delta$ uniformly in $R$ by the periodic deletion rule
in Section~\ref{sec:block}.
Moreover, since $\mathbb P_R(t\in J)=\delta$ for every $t$,
$\mathbb P_R(t,s\in J)\le\delta$ for every $t,s$.
Independence of the phase and the data therefore gives
\[
\begin{aligned}
 \E_R\E_0\|\nabla_JF(Y)\|^4
 &=\sum_{t,s=1}^n\mathbb P_R(t,s\in J)
     \E_0[|\partial_{y_t}F(Y)|^2|\partial_{y_s}F(Y)|^2]\\
 &\le\delta\E_0\|\nabla_YF(Y)\|^4.
\end{aligned}
\]
A second application of Cauchy--Schwarz, now with respect to $R$,
yields the common deletion bound
\begin{equation*}
\begin{aligned}
 &\E_R\E_0|F(Y)-\E_0(F(Y)\mid Y_I)|^2\\
 &\quad\le Cn\delta\,
         \E_R[(\E_0\|\nabla_JF(Y)\|^4)^{1/2}]\\
 &\quad\le Cn\delta\,
         (\E_R\E_0\|\nabla_JF(Y)\|^4)^{1/2}\\
 &\quad\le Cn\delta^{3/2}(\E_0\|\nabla_YF(Y)\|^4)^{1/2}.
\end{aligned}
\end{equation*}
All constants in this bound are independent of the phase and $n$.

For $a\in\{\alpha,\eta,H\}$, Fisher's identity
\eqref{lm:eq:whitened-score} gives
\[
 S_{n,a}=\E_0[Q_{n,a}\mid Y],\qquad
 Q_{n,a}=\tfrac12\{\zeta^\top A^Y_{n,a}\zeta-\tr A^Y_{n,a}\}.
\]
The posterior gradient bound with $\Phi(\zeta)=Q_{n,a}$ gives
\[
\begin{aligned}
 \E_0\|\nabla_YS_{n,a}\|^4
 &\le16\E_0\|A^Y_{n,a}\zeta\|^4\\
 &=16\left\{\big(\tr[(A^Y_{n,a})^2]\big)^2
             +2\tr[(A^Y_{n,a})^4]\right\}\\
 &\le48\|A^Y_{n,a}\|_{\F}^4\le Cn^2,
\end{aligned}
\]
where the last inequality follows from \eqref{lm:eq:G1}.
Since $S_{n,I,\vartheta}=\E_0[S_{n,\vartheta}\mid Y_I]$,
the deletion bound applied to each score component yields
\[
\begin{aligned}
 \E_R\E_0\|S_{n,\vartheta}-S_{n,I,\vartheta}\|^2
 &=\sum_a\E_R\E_0|S_{n,a}-\E_0(S_{n,a}\mid Y_I)|^2\\
 &\le Cn\delta^{3/2}\sum_a(\E_0\|\nabla_YS_{n,a}\|^4)^{1/2}\\
 &\le Cn^2\delta^{3/2}.
\end{aligned}
\]
This proves \eqref{lm:eq:delete}.

For fixed $h$, recall that the complete Gaussian likelihood ratio is
\[
 \Lambda_n^X(h)=(\det K_n(h))^{-1/2}
       \exp\{\tfrac12\zeta^\top B_n\zeta\},
 \qquad B_n=\Id_n-K_n(h)^{-1}.
\]
The noise law and whitening transformation are parameter-independent,
so marginalization gives $\Lambda_n(h)=\E_0[\Lambda_n^X(h)\mid Y]$.
By \eqref{lm:eq:G1}, \eqref{lm:eq:local-Taylor}
and \eqref{lm:eq:G3},
\[
\begin{aligned}
 \|K_n(h)-\Id_n\|_{\op}&=o(1),\\
 \|K_n(h)-\Id_n\|_{\F}
 &\le n^{-1/2}\sum_a|h_a|\|A^Y_{n,a}\|_{\F}+C_hn^{-1/2}
 =O(1).
\end{aligned}
\]
Consequently $\|K_n(h)^{-1}\|_{\op}=O(1)$, and the identity
$B_n=K_n(h)^{-1}(K_n(h)-\Id_n)$ yields
\[
 \|B_n\|_{\op}=o(1),\qquad \|B_n\|_{\F}=O(1).
\]
For every fixed $p>1$, $p\|B_n\|_{\op}\le1/2$ for all sufficiently
large $n$. The Gaussian determinant formula gives
\[
 \E_0[(\Lambda_n^X(h))^p]
 =\frac{(\det(\Id_n-B_n))^{p/2}}
        {(\det(\Id_n-pB_n))^{1/2}}.
\]
Writing $\lambda_i(B_n)$ for the eigenvalues of $B_n$, Taylor expansion
of $\log(1-x)$, with cancellation of the linear terms, yields
\[
\begin{aligned}
 \log\E_0[(\Lambda_n^X(h))^p]
 &=\frac12\sum_{i=1}^n
   \{p\log(1-\lambda_i(B_n))-\log(1-p\lambda_i(B_n))\}\\
 &\le C_p\sum_{i=1}^n\lambda_i(B_n)^2
 =C_p\|B_n\|_{\F}^2\le C_{h,p}.
\end{aligned}
\]
Also, diagonalizing $B_n$ and using Minkowski's inequality in $L^4$
for the squared norm gives
\[
 (\E_0\|B_n\zeta\|^8)^{1/4}\le C\|B_n\|_{\F}^2\le C_h.
\]
Applying the posterior gradient bound with
$\Phi(\zeta)=\Lambda_n^X(h)$ and using
$\nabla_z\Lambda_n^X(h)=\Lambda_n^X(h)B_n\zeta$,
we obtain by H\"older's inequality, for all sufficiently large $n$,
\[
\begin{aligned}
 \E_0\|\nabla_Y\Lambda_n(h)\|^4
 &\le16\E_0[(\Lambda_n^X(h))^4\|B_n\zeta\|^4]\\
 &\le16(\E_0[(\Lambda_n^X(h))^8])^{1/2}
       (\E_0\|B_n\zeta\|^8)^{1/2}\le C_h.
\end{aligned}
\]
Finally, the deletion bound with $F(Y)=\Lambda_n(h)$ gives
\[
\begin{aligned}
 &\E_R\E_0|\Lambda_n(h)-\E_0(\Lambda_n(h)\mid Y_I)|^2\\
 &\qquad\le Cn\delta^{3/2}(\E_0\|\nabla_Y\Lambda_n(h)\|^4)^{1/2}
 \le C_hn\delta^{3/2},
\end{aligned}
\]
which proves \eqref{lm:eq:LR-delete}.
\end{proof}

Let
\[
 \cI_{n,\vartheta}=\E_0[S_{n,\vartheta}S_{n,\vartheta}^\top],
 \qquad
 \cI_{n,I,\vartheta}=\E_0[S_{n,I,\vartheta}S_{n,I,\vartheta}^\top]
\]
be the covariance-parameter Fisher information matrices of the full and
retained whitened experiments at $\vartheta_0$, respectively.
Orthogonality of conditional expectations yields the \emph{exact}
nonnegative matrix identity
\[
 \cI_{n,\vartheta}-\cI_{n,I,\vartheta}
 =\E[(S_{n,\vartheta}-S_{n,I,\vartheta})(S_{n,\vartheta}-S_{n,I,\vartheta})^\top].
\]
Apply Lemma~\ref{lm:lem:hell-to-I} with $N=n$ to the families in
Theorem~\ref{lm:thm:comparison}. The uniform second-root-density bound is
supplied by Lemma~\ref{lm:lem:root}; the exceptional block information
is $O(b\log^2n)$. Thus
\begin{equation}\label{lm:eq:multiscale}
\boxed{\begin{aligned}
 \norm{\frac{\cI_{n,\vartheta}}{n}-\frac{\mathcal J_b}{b}}
 \le C\Bigg[&n\left(\frac gb\right)^{3/2}
 +\left(\frac nb g^{-\beta}\right)^{1/4}
 +\left(\frac{\log(1+b/g)}b\right)^{1/4}\\
 &+\left(\frac{(1+\log n)^3}{n}\right)^{1/4}
 +\frac gb+\frac{b\log^2 n}{n}\Bigg].
\end{aligned}}
\end{equation}
The factor $n\delta^{3/2}$ in the first term is correct: it bounds
the \emph{difference of information matrices} directly through the
conditional-projection identity, rather than through a general
Cauchy--Schwarz comparison of two scores.

\begin{proposition}
\label{lm:prop:limit}
For the AR(1)--fGn model, by Lemma~\ref{lm:lem:allG},
there exists a finite nonnegative matrix $\mathcal J$ such that
\begin{equation}\label{lm:eq:Ilm}
 \frac{\cI_{n,\vartheta}}{n}\longrightarrow\mathcal J,
 \qquad \frac{\mathcal J_n}{n}\longrightarrow\mathcal J.
\end{equation}
\end{proposition}
\begin{proof}
Set $g=\lfloor n^{1/6}\rfloor$ and allow $b$ to vary throughout
$[n^a,n^c]$, where
$a=1-\beta/20$ and $c=1-\beta/30$; hence $0<a<c<1$.
Every term on the right of \eqref{lm:eq:multiscale} is $O(n^{-\kappa})$
for some $\kappa=\kappa(\beta)>0$, uniformly in that interval.
Thus any two indices $u,v\in[n^a,n^c]$ satisfy
\[
 \norm{\mathcal J_u/u-\mathcal J_v/v}\le 2Cn^{-\kappa}.
\]
To prove Cauchy convergence, choose a fixed $\rho\in(1,c/a)$.
For any $u<v$ sufficiently large, connect them by a sequence
$u=u_0<u_1<\cdots<u_L=v$ with
$u_{j+1}\le u_j^{\rho}$, and for each pair choose a common parent
$N_j\asymp u_j^{1/a}$. The two indices lie in
$[N_j^a,N_j^c]$ up to harmless rounding. The increment is
$O(N_j^{-\kappa})=O(u_j^{-\kappa/a})$.
Choosing intermediate indices that grow by a fixed power greater
than one shows that the sum of these errors is at most
$C u^{-\kappa/a}$, uniformly in the larger endpoint $v$.
Hence $\mathcal J_n/n$ is Cauchy and converges.
Finally \eqref{lm:eq:multiscale} with any allowed $b$ transfers its
limit to $\cI_{n,\vartheta}/n$.
\end{proof}

\begin{lemma}\label{lm:lem:positive}
The matrix $\mathcal J$ obtained in Proposition~\ref{lm:prop:limit} is
positive definite.
\end{lemma}
\begin{proof}
For the stationary auxiliary process
$Y_t^\infty=\zeta_t+\sum_{j\ge0}a_j\psi_{t-j}$,
keep $a_j$ fixed under the local covariance experiment.
For a sufficiently large but fixed integer $K$ consider
$F_t=((Y_t^\infty)^2,Y_t^\infty Y_{t+1}^\infty,
 Y_t^\infty Y_{t+K}^\infty)^\top$.
The Jacobian of its expectation in the parameter order
$(\alpha,\eta,H)$ at the truth is
\[
 D_K=\begin{pmatrix}
 0&1&\widehat s_H(0)\\
 1&0&\widehat s_H(1)\\
 \alpha_0^{K-1}&0&\widehat s_H(K)
 \end{pmatrix}.
\]
Because $\widehat s_H(K)=K^{-1}+o(K^{-1})$ and
$|\alpha_0|<1$, $\det D_K\ne0$ for all sufficiently large
fixed $K$. The Gaussian innovations are iid and $a\in\ell^1$;
$\psi$ has a finite fourth moment. A direct product-cumulant expansion
shows $\sum_{j\in\mathbb Z}\|\Cov(F_0,F_j)\|<\infty$.
Consequently $\Var(\sum_{t=1}^{b-K}F_t)\preceq Cb\Id_3$.
The score identity followed by the covariance information inequality gives
$\mathcal J_b\succeq cbD_K^\top D_K\succeq c'b\Id_3$.
Taking the limit proves $\mathcal J\succ0$.
\end{proof}

\subsection{LAN for the observed covariance parameters}
For the product experiment $Q_{n,I,h}$ of
Section~\ref{lm:sec:copy}, the auxiliary score and central sequence
are
\[
 S^Q_{n,I,\vartheta}
 =\sqrt n\left.\nabla_h\log q_{I,h}(Y_I)\right|_{h=0},
 \qquad
 \Delta_{n,\vartheta}^Q
 =\frac{S^Q_{n,I,\vartheta}}{\sqrt n}.
\]
Under $Q_{n,I,0}$ the central sequence is the sum of independent
observed block scores divided by $\sqrt n$. The Gaussian complete-data score of a stationary
$b$-block is a quadratic form with Frobenius norm $O(\sqrt b)$;
conditional Jensen gives $\E\norm{S^Q_{b,\vartheta}}^4\le Cb^2$ under the stationary auxiliary null law.
Since $b=o(n)$, Lyapunov's theorem and \eqref{lm:eq:Ilm} give
\begin{equation}\label{lm:eq:QCLT}
 \Delta_{n,\vartheta}^Q\xrightarrow{\mathcal L} N_3(0,\mathcal J).
\end{equation}
The exceptional blocks contribute $o_{L^2}(1)$ after normalization.

\begin{lemma}\label{lm:lem:blockLAN}
Under the uniform bounds in Lemma~\ref{lm:lem:root}, the independent
product experiment satisfies, for every fixed $h\in\mathbb R^3$,
\begin{equation}\label{lm:eq:QLAN}
 \log\frac{dQ_{n,I,h}}{dQ_{n,I,0}}
 =h^\top\Delta_{n,\vartheta}^Q-\tfrac12h^\top\mathcal J h
 +o_{Q_{n,I,0}}(1).
\end{equation}
\end{lemma}
\begin{proof}
All expectations and probability remainders in this proof are under
$Q_{n,I,0}$. For the $j$th complete retained block put
\[
 \Lambda^Q_{n,j}(h)
 =\frac{q_{B_j,h}(Y_{B_j})}{q_{B_j,0}(Y_{B_j})},
 \qquad
 t_j=\left.\frac{d}{du}\log q_{B_j,uh}(Y_{B_j})\right|_{u=0}.
\]
Taylor's theorem for its square-root density gives
\[
 \sqrt{\Lambda^Q_{n,j}(h)}=1+\tfrac12t_j+r_j,
 \quad\E r_j^2\le Cb^2/n^2.
\]
The sum over blocks of these $L^2$ remainders is
$\sum_j\E r_j^2=O(b/n)=o(1)$. Moreover,
$\sum_j\E|t_j|^4=O(b/n)=o(1)$, and
$\sum_jt_j^2\to h^\top\mathcal J h$ in probability.
From $\E\Lambda^Q_{n,j}(h)=1$,
\[
 2\E r_j+\tfrac14\E t_j^2+\E(r_jt_j)+\E r_j^2=0.
\]
Summing gives
$\sum_j r_j=-\frac18h^\top\mathcal J h+o_{Q_{n,I,0}}(1)$:
its centered fluctuations have vanishing total variance and
$\sum_j|\E r_jt_j|=O(\sqrt{b/n})$.
Using $2\log(1+t_j/2+r_j)=
 t_j+2r_j-t_j^2/4+o_{Q_{n,I,0}}(1)$ after summation gives
\eqref{lm:eq:QLAN}. The exceptional block contribution vanishes
by the stated moment bounds.
\end{proof}

\begin{theorem}
\label{lm:thm:covLAN}
For the model \eqref{eq:model} with fixed $\mu$ at every interior $\vartheta_0$ with $1/2<H_0<1$,
\begin{equation}\label{lm:eq:PLan}
 \log\frac{p_{n,(\mu_0,\vartheta_0+h/\sqrt n)}(U_{1:n})}
              {p_{n,(\mu_0,\vartheta_0)}(U_{1:n})}
 =h^\top\frac{S_{n,\vartheta}}{\sqrt n}-\tfrac12h^\top\mathcal J h
 +o_{P_{n,\theta_0}}(1),
 \quad\frac{S_{n,\vartheta}}{\sqrt n}\xrightarrow{\mathcal L} N_3(0,\mathcal J).
\end{equation}
\end{theorem}
\begin{proof}
With the choice \eqref{lm:eq:choice},
\[
 n(g/b)^{3/2}=O(n^{-1/4+\beta/16})=o(1),
 \qquad
 (n/b)g^{-\beta}=O(n^{-\beta/8})=o(1).
\]
Since
\[
 \E_{\Pp}[\Lambda_n(h)\mid Y_I,R]
 =\frac{p^Y_{I,h}(Y_I)}{p^Y_{I,0}(Y_I)},
\]
the deletion bounds \eqref{lm:eq:delete} and
\eqref{lm:eq:LR-delete} give
\[
\begin{aligned}
 \Lambda_n(h)-\frac{p^Y_{I,h}(Y_I)}{p^Y_{I,0}(Y_I)}
 &=o_{L^2(\Pp)}(1),\\
 S_{n,\vartheta}-S_{n,I,\vartheta}
 &=o_{L^2(\Pp)}(\sqrt n).
\end{aligned}
\]

By \eqref{lm:eq:final-hellinger}, uniformly in $R$,
\[
 \|P_{n,I,h}-Q_{n,I,h}\|_{\TV}=o(1)
\]
at the null and each local alternative. In particular,
\[
 \E_R\E_{Q_{n,I,h}}
 \left|\frac{p^Y_{I,h}(Y_I)}{q_{I,h}(Y_I)}-1\right|
 =2\E_R\|P_{n,I,h}-Q_{n,I,h}\|_{\TV}
 =o(1).
\]
The uniform-in-$R$ auxiliary LAN expansion
\eqref{lm:eq:QLAN} and Le Cam's first lemma imply mutual
contiguity of the joint auxiliary null and alternative laws
of $(R,Y_I)$. Together with the total-variation comparison
at the null, this gives
\[
 \log\frac{p^Y_{I,h}(Y_I)}{q_{I,h}(Y_I)}
 =o_{\Pp}(1),
 \qquad
 \log\frac{p^Y_{I,0}(Y_I)}{q_{I,0}(Y_I)}
 =o_{\Pp}(1).
\]
Consequently,
\[
\begin{aligned}
 \log\frac{p^Y_{I,h}(Y_I)}{p^Y_{I,0}(Y_I)}
 &=\log\frac{q_{I,h}(Y_I)}{q_{I,0}(Y_I)}
 +o_{\Pp}(1)\\
 &=h^\top\Delta_{n,\vartheta}^Q
 -\frac12h^\top\mathcal J h+o_{\Pp}(1).
\end{aligned}
\]
Similarly, \eqref{lm:eq:QCLT} and the uniform
total-variation comparison yield
\[
 \Delta_{n,\vartheta}^Q
 \xrightarrow[\Pp]{\mathcal L}N_3(0,\mathcal J).
\]
In particular,
\[
 \frac{p^Y_{I,0}(Y_I)}{p^Y_{I,h}(Y_I)}
 =O_{\Pp}(1).
\]
Hence, by \eqref{lm:eq:LR-delete},
\[
 \frac{\Lambda_n(h)}
 {p^Y_{I,h}(Y_I)/p^Y_{I,0}(Y_I)}
 =1+o_{\Pp}(1),
\]
and therefore
\begin{equation}\label{lm:eq:YLAN}
 \log\Lambda_n(h)
 =h^\top\Delta_{n,\vartheta}^Q
 -\frac12h^\top\mathcal J h+o_{\Pp}(1).
\end{equation}

By \eqref{lm:eq:derivative-transfer}, with derivatives taken
with respect to the original covariance parameter $\vartheta$,
\[
\begin{aligned}
 &\E_{\Pp}\left\|
 \frac{S_{n,I,\vartheta}}{\sqrt n}
 -\sqrt{\frac{q_{I,0}(Y_I)}{p^Y_{I,0}(Y_I)}}
 \Delta_{n,\vartheta}^Q
 \right\|^2\\
 &\quad=
 \frac1n\E_R\int
 \left\|
 \sqrt{p^Y_{I,0}}S_{n,I,\vartheta}
 -\sqrt{q_{I,0}}S^Q_{n,I,\vartheta}
 \right\|^2\,\dd y_I
 =o(1).
\end{aligned}
\]
Since
\[
 \sqrt{\frac{q_{I,0}(Y_I)}{p^Y_{I,0}(Y_I)}}
 =1+o_{\Pp}(1),
 \qquad
 \Delta_{n,\vartheta}^Q=O_{\Pp}(1),
\]
we obtain
\[
 \frac{S_{n,I,\vartheta}}{\sqrt n}
 -\Delta_{n,\vartheta}^Q=o_{\Pp}(1).
\]
Together with \eqref{lm:eq:delete}, this yields
\[
 \frac{S_{n,\vartheta}}{\sqrt n}
 =\Delta_{n,\vartheta}^Q+o_{\Pp}(1).
\]
Substituting into \eqref{lm:eq:YLAN}, we conclude that
\[
 \log\Lambda_n(h)
 =h^\top\frac{S_{n,\vartheta}}{\sqrt n}
 -\frac12h^\top\mathcal J h+o_{\Pp}(1),
 \qquad
 \frac{S_{n,\vartheta}}{\sqrt n}
 \xrightarrow[\Pp]{\mathcal L}N_3(0,\mathcal J).
\]

Finally, by the fixed invertible transformation
in \eqref{lm:eq:Y},
\[
 \Lambda_n(h)
 =\frac{p^Y_{n,h}(Y)}{p^Y_{n,0}(Y)}
 =\frac{p_{n,(\mu_0,\vartheta_n(h))}(U_{1:n})}
        {p_{n,\theta_0}(U_{1:n})}.
\]
Since both $\Lambda_n(h)$ and $S_{n,\vartheta}$ do not depend on $R$,
the preceding conclusions hold under $P_{n,\theta_0}$.
This proves \eqref{lm:eq:PLan}.
\end{proof}

\subsection{The location information and observed score}
\label{lm:sec:muinfo}
With $\tau^2=\Var(\psi_0)$ as defined in Section~2.1, let $\Sigma_n(\vartheta)=\Gamma_n(\vartheta)+\tau^2\Id_n$, and
\[
 I_n^G(\vartheta)=\mathbf1^\top\Gamma_n(\vartheta)^{-1}\mathbf1,
 \quad J_n(\vartheta)=\mathbf1^\top
 (\Gamma_n(\vartheta)+\tau^2\Id_n)^{-1}\mathbf1.
\]
Denote by $\cI_H$ the Cameron--Martin information for the
deterministic drift $t\mapsto t$ in fBm observed on $[0,1]$.
Its standard fundamental-martingale evaluation \cite{KLB} is
\begin{equation}\label{lm:eq:IH}
 \cI_H=\frac{\Gamma(3/2-H)}
 {2H\,\Gamma(3-2H)\Gamma(H+1/2)}.
\end{equation}
\begin{lemma}\label{lm:lem:meaninfo}
For every fixed interior $\vartheta=(\alpha,\eta,H)$ with $1/2<H<1$,
\begin{equation}\label{lm:eq:meanlim}
 I_n^G(\vartheta)\sim J_n(\vartheta)\sim
 \cI_{\mu\mu}(\vartheta)n^{2-2H},\qquad
 \cI_{\mu\mu}(\vartheta)
 =\frac{(1-\alpha)^2}{\sigma^2}\cI_H.
\end{equation}
\end{lemma}
\begin{proof}
Transform the Gaussian $X$ by
$F_1=X_1$, $F_t=X_t-\alpha X_{t-1}=\sigma\varepsilon_t^H$ for $t\ge2$.
The derivative of the mean vector becomes
$(1,1-\alpha,\ldots,1-\alpha)^\top$.
Let $C_n=\Cov(F_{2:n})$ and
$T_n^F=(1-\alpha)\mathbf1^\top C_n^{-1}F_{2:n}$.
Gaussian regression yields the exact information decomposition
\[
 I_n^G=(1-\alpha)^2\mathbf1^\top C_n^{-1}\mathbf1
 +\frac{\{1-\Cov(X_1,T_n^F)\}^2}
 {\Var(X_1\mid F_{2:n})}.
\]
Write $I_n^F=\Var(T_n^F)$. By fBm self-similarity and the
martingale/RKHS projection of a linear drift,
\[
 I_n^F\sim\frac{(1-\alpha)^2}{\sigma^2}
 \cI_H n^{2-2H}.
\]
For every fixed $j\ge2$, Gaussian regression gives
$\Cov(F_j,T_n^F)/\sqrt{I_n^F}=(1-\alpha)/\sqrt{I_n^F}\to0$.
The normalized $T_n^F$ lie in the Gaussian Hilbert space spanned by
$F_j$, $j\ge2$, and are bounded in norm, so they converge weakly to
zero in that space. Thus
$\Cov(X_1,T_n^F)=o(\sqrt{I_n^F})$.
The fGn spectrum obeys $\int f_H^{-1}<\infty$;
minimality of the stationary fGn sequence implies
$\inf_n\Var(X_1\mid F_{2:n})>0$. Indeed, after conditioning
on all fGn variables except $\varepsilon_1^H$, the residual part of $X_1$
is $\sigma$ times the nondegenerate residual of $\varepsilon_1^H$.
Conditioning on the future variables $\varepsilon_2^H,\varepsilon_3^H,\ldots$
reveals no more information than conditioning on all variables
except $\varepsilon_1^H$, which proves the uniform lower bound.
Hence the additional information in the first coordinate is
$o(I_n^F)$ and $I_n^G\sim I_n^F$.

The upper bound $J_n\le I_n^G$ follows from
$\Gamma_n+\tau^2\Id_n\succeq\Gamma_n$.
For fixed $m$ partition indices $2,\ldots,n$ into $m$ consecutive
groups of asymptotic proportions $1/m$ and take the observable
linear statistics
\[
 Z_{j,n}=n^{-H}\sum_{t=k_{j-1}+1}^{k_j}
 (U_t-\alpha U_{t-1}),\qquad j=1,\ldots,m.
\]
Under a unit mean shift of $U$, their derivatives are
$(1-\alpha)n^{-H}(k_j-k_{j-1})$.
After multiplying this derivative vector by $n^{H-1}$,
it converges to $(1-\alpha)m^{-1}\mathbf1_m$.
Their covariance converges to that of the $m$ fBm increments
$\sigma(B^H(j/m)-B^H((j-1)/m))$, because the independent
observation noise contributes only
$O(n^{1-2H})\to0$ in covariance.
The linear information inequality implies
\[
 \liminf_n n^{2H-2}J_n
 \ge\frac{(1-\alpha)^2}{\sigma^2}\cI_{H,m},
\]
where $\cI_{H,m}$ is the drift information from the $m$ grid
increments. As $m\to\infty$, the Gaussian Hilbert-space projection
increases to $\cI_H$. Together with the Gaussian upper bound,
this proves $J_n\sim I_n^G$.
\end{proof}

\begin{lemma}\label{lm:lem:loc}
For every fixed $M$ and $\vartheta_n(k)=\vartheta_0+k/\sqrt n$,
\begin{equation}\label{lm:eq:meanunif}
 \sup_{\|k\|\le M}\left|n^{2H_0-2}I_n^G(\vartheta_n(k))
 -\cI_{\mu\mu}(\vartheta_0)\right|\to0,
 \qquad
 \sup_{\|k\|\le M}n^{2H_0-2}
 \{I_n^G(\vartheta_n(k))-J_n(\vartheta_n(k))\}\to0.
\end{equation}
For a covariance parameter $\vartheta$, define
\[
 T_{n,\mu}(\vartheta)=(\Gamma_n(\vartheta)^{-1}\mathbf1_n)^\top X_{1:n},
 \quad v_n(\vartheta)=\Sigma_n(\vartheta)^{-1}\mathbf1_n,
 \quad \mathsf V_n(\vartheta)=v_n(\vartheta)^\top(U_{1:n}-\mu_0\mathbf1_n).
\]
At the truth, abbreviate these by $T_{n,\mu}$, $v_n$, and $\mathsf V_n$,
respectively.
Then
\begin{equation}\label{lm:eq:locscore}
 \E|T_{n,\mu}-\mathsf V_n|^2=I_n^G-J_n,
 \quad \E|S_{n,\mu}-\mathsf V_n|^2\le I_n^G-J_n,
 \quad n^{H_0-1}S_{n,\mu}\xrightarrow{\mathcal L} N(0,\cI_{\mu\mu}).
\end{equation}
\end{lemma}
\begin{proof}
By Lemma~\ref{lm:lem:allG},
\[
 \sup_{\|k\|\le M}\|\Gamma_n(\vartheta_0)^{-1/2}\Gamma_n(\vartheta_n(k))
 \Gamma_n(\vartheta_0)^{-1/2}-\Id_n\|_\op\to0.
\]
The same holds with $\Gamma_n$ replaced by $\Sigma_n$, because
$\|\Sigma_n(\vartheta_0)^{-1/2}\Gamma_n(\vartheta_0)^{1/2}\|_\op\le1$.
Inverting the Loewner inequalities gives
$I_n^G(\vartheta_n(k))=(1+o(1))I_n^G(\vartheta_0)$ and
$J_n(\vartheta_n(k))=(1+o(1))J_n(\vartheta_0)$ uniformly.
Lemma~\ref{lm:lem:meaninfo} gives \eqref{lm:eq:meanunif}.
By independence of $X$ and $\psi$,
$\E T_{n,\mu}^2=I_n^G$, $\E \mathsf V_n^2=J_n$, and
$\E T_{n,\mu}\mathsf V_n=J_n$. The first identity in
\eqref{lm:eq:locscore} follows by expanding the square, the second by
conditional Jensen and Fisher's identity.
Since $T_{n,\mu}$ is exactly Gaussian and
$\E|T_{n,\mu}-\mathsf V_n|^2=o(n^{2-2H_0})$, the last claim follows.
\end{proof}

\subsection{Completion of the joint LAN proof}
\begin{proposition}\label{lm:thm:jointLAN}
At any interior $\theta_0=(\mu_0,\alpha_0,\eta_0,H_0)$,
$|\alpha_0|<1$, $\eta_0\in\mathbb R$, and $1/2<H_0<1$,
with $\vartheta=(\alpha,\eta,H)$ and $\vartheta_0=(\alpha_0,\eta_0,H_0)$, for every fixed $t\in\mathbb R$
and $k\in\mathbb R^3$,
\begin{align}\label{lm:eq:jointLAN}
 &\log\frac{p_{n,(\mu_0+t n^{H_0-1},\vartheta_0+k/\sqrt n)}(U_{1:n})}
 {p_{n,(\mu_0,\vartheta_0)}(U_{1:n})}\notag\\
 &\qquad= t n^{H_0-1} S_{n,\mu}
 +k^\top\frac{S_{n,\vartheta}}{\sqrt n}
 -\frac12t^2\cI_{\mu\mu}
 -\frac12k^\top\mathcal J k+o_{P_{n,\theta_0}}(1).
\end{align}
Furthermore,
\begin{equation}\label{lm:eq:jointscore}
 \begin{pmatrix}n^{H_0-1}S_{n,\mu}\\n^{-1/2}S_{n,\vartheta}\end{pmatrix}
 \xrightarrow{\mathcal L} N_4\left(0,
 \begin{pmatrix}\cI_{\mu\mu}&0\\0&\mathcal J\end{pmatrix}\right),
 \qquad \mathcal J\succ0.
\end{equation}
Here $\cI_{\mu\mu}=(1-\alpha_0)^2\sigma_0^{-2}\cI_{H_0}$
with $\cI_H$ given in \eqref{lm:eq:IH}.
\end{proposition}
\begin{proof}
Fix $k$, put $\vartheta_n=\vartheta_0+k/\sqrt n$ and
$u_n=t n^{H_0-1}$. Under $P_{n,(\mu_0,\vartheta_n)}$,
the complete-data Gaussian location likelihood ratio is
\[
 \exp\{u_nT_{n,\mu}(\vartheta_n)
 -\tfrac12u_n^2I_n^G(\vartheta_n)\}.
\]
Its conditional expectation given $U$ is the exact observed
location likelihood ratio. By Lemma~\ref{lm:lem:loc},
$u_n^2\E_{\vartheta_n}|T_{n,\mu}(\vartheta_n)-\mathsf V_n(\vartheta_n)|^2\to0$.
The exponentials of both $u_nT$ and $u_nV$ have locally bounded
moments of some order $p>1$: $u_nT$ is Gaussian with bounded variance,
while the log--$\chi^2$ part of $u_nV$ has coefficients with sum
of squares tending to zero, and its moment generating function is
finite near zero. The mean value inequality, H\"older, and
conditional Jensen therefore give
\[
 \E_{\mu_0,\vartheta_n}\left|\frac{p_{n,(\mu_0+u_n,\vartheta_n)}}
 {p_{n,(\mu_0,\vartheta_n)}}-
 e^{u_n \mathsf V_n(\vartheta_n)-u_n^2 I_n^G(\vartheta_n)/2}\right|\to0.
\]
The local covariance Gaussian relative bounds in
Lemma~\ref{lm:lem:allG} imply mutual contiguity of
$P_{n,(\mu_0,\vartheta_n)}$ and $P_{n,(\mu_0,\vartheta_0)}$ by Gaussian
likelihood-ratio moment bounds and the parameter-independent
noise channel. Thus the approximation also holds in $P_{n,\theta_0}$-probability.

For fixed $k$, write $\Sigma_0=\Sigma_n(\vartheta_0)$.
The identity
\[
 \Sigma_0^{1/2}\{v_n(\vartheta_n)-v_n(\vartheta_0)\}
 =\{\Sigma_0^{1/2}\Sigma_n(\vartheta_n)^{-1}\Sigma_0^{1/2}
     -\Id_n\}\Sigma_0^{1/2}v_n(\vartheta_0)
\]
shows
\[
 \Var_{P_{n,\theta_0}}\left(u_n\{\mathsf V_n(\vartheta_n)-\mathsf V_n(\vartheta_0)\}\right)
 \le u_n^2\|\Sigma_0^{1/2}\Sigma_n(\vartheta_n)^{-1}
       \Sigma_0^{1/2}-\Id_n\|_\op^2 J_n(\vartheta_0)=o(1).
\]
The mean is zero; thus the difference tends to zero in $P_{n,\theta_0}$-probability.
By Lemma~\ref{lm:lem:loc}, $u_n^2 I_n^G(\vartheta_n)\to t^2\cI_{\mu\mu}$
and $u_n\{\mathsf V_n(\vartheta_0)-S_{n,\mu}\}\to0$ in $L^2$.
Taking logarithms of the positive likelihood ratios gives
\[
 \log\frac{p_{n,(\mu_0+u_n,\vartheta_n)}}{p_{n,(\mu_0,\vartheta_n)}}
 =u_nS_{n,\mu}-\tfrac12 t^2\cI_{\mu\mu}+o_{P_{n,\theta_0}}(1).
\]

Use the exact identity
\[
 \frac{p_{n,(\mu_0+u_n,\vartheta_n)}}{p_{n,(\mu_0,\vartheta_0)}}
 =\frac{p_{n,(\mu_0+u_n,\vartheta_n)}}{p_{n,(\mu_0,\vartheta_n)}}
  \frac{p_{n,(\mu_0,\vartheta_n)}}{p_{n,(\mu_0,\vartheta_0)}}.
\]
Theorem~\ref{lm:thm:covLAN} supplies the covariance contribution,
proving \eqref{lm:eq:jointLAN}.

The separate score central limit theorems imply tightness of
$\Delta_n=R_n^{-1}S_n$, with the same $R_n$ as in the main theorem.
Choose any convergent subsequence $\Delta_{n_j}\xrightarrow{\mathcal L} Z$.
For fixed $u=(t,k)\in\mathbb R^4$, \eqref{lm:eq:jointLAN} gives
\[
 \frac{p_{n_j,\theta_0+R_{n_j}^{-1}u}(U_{1:n_j})}{p_{n_j,\theta_0}(U_{1:n_j})}
 \xrightarrow{\mathcal L}\exp\{u^\top Z-\tfrac12u^\top
 \operatorname{diag}(\cI_{\mu\mu},\mathcal J)u\},
\]
where $R_n=\operatorname{diag}(n^{1-H_0},\sqrt n,\sqrt n,\sqrt n)$.
The observed likelihood is the conditional expectation of the joint
complete Gaussian likelihood ratio. Local covariance operator and
Frobenius bounds and the $O(1)$ standardized mean norm imply, via
the Gaussian determinant formula, that for each fixed $u$ there exists
$p>1$ with the likelihood ratios bounded in $L^p(P_{n,\theta_0})$.
Uniform integrability and the exact normalization
\[
 \E_0\left[\frac{p_{n,\theta_0+R_n^{-1}u}(U_{1:n})}
 {p_{n,\theta_0}(U_{1:n})}\right]=1
\]
therefore give
\[
 \E e^{u^\top Z}=
 \exp\{\tfrac12u^\top\operatorname{diag}(\cI_{\mu\mu},
 \mathcal J)u\}\quad (u\in\mathbb R^4).
\]
This is the Gaussian moment-generating function, so every
subsequential limit is the same normal distribution. Together with
Lemma~\ref{lm:lem:positive} this proves \eqref{lm:eq:jointscore}.

For each $a\in\{\alpha,\eta,H\}$, with $v_n(\vartheta_0)$
held fixed, the observable statistic
$\mathsf V_n=v_n(\vartheta_0)^\top(U-\mu_0\mathbf1)$ has mean zero
under every covariance parameter. Differentiating this expectation
therefore gives $\E_0[\mathsf V_n S_{n,a}]=0$. Consequently,
\[
 \abs{\E_0[S_{n,\mu}S_{n,a}]}
 \le \{I_n^G-J_n\}^{1/2}\{\E_0S_{n,a}^2\}^{1/2}
 =o(n^{3/2-H_0}),
\]
by Lemma~\ref{lm:lem:loc} and Proposition~\ref{lm:prop:limit}.
Moreover $\E_0S_{n,\mu}^2\sim\cI_{\mu\mu}n^{2-2H_0}$ by
\eqref{lm:eq:locscore}. Thus, in the notation of the main theorem,
\[
 R_n^{-1}\cI_n R_n^{-1}\longrightarrow
 \cI(\theta_0)=
 \begin{pmatrix}\cI_{\mu\mu}&0\\0&\mathcal J\end{pmatrix},
 \qquad \cI_{\vartheta\vartheta}=\mathcal J.
\]
Together with the joint likelihood expansion and score CLT, this
completes the long-memory part of Theorem~\ref{thm:FSV-LAN}.

\end{proof}

\end{document}